\documentclass[11pt,reqno]{amsart}
\usepackage[a4paper,margin=25mm]{geometry}
\usepackage{amsmath,amssymb,amsthm,mathtools,booktabs,array}
\usepackage[colorlinks=true,linkcolor=blue,citecolor=blue,urlcolor=blue]{hyperref}
\allowdisplaybreaks[2]
\newtheorem{theorem}{Theorem}[section]
\newtheorem{proposition}[theorem]{Proposition}
\newtheorem{lemma}[theorem]{Lemma}
\newtheorem{corollary}[theorem]{Corollary}
\theoremstyle{definition}
\newtheorem{definition}[theorem]{Definition}
\newtheorem{example}[theorem]{Example}
\theoremstyle{remark}
\newtheorem{remark}[theorem]{Remark}
\newcommand{\g}{\mathfrak g}
\newcommand{\gh}{\widehat{\mathfrak g}}
\newcommand{\un}{\mathfrak u_-}
\newcommand{\up}{\mathfrak u_+}
\newcommand{\PP}{\mathcal P}
\newcommand{\OO}{\mathcal O}
\DeclareMathOperator{\Ext}{Ext}
\DeclareMathOperator{\Hom}{Hom}
\DeclareMathOperator{\Tr}{Tr}
\DeclareMathOperator{\CT}{CT}
\title[Maximal ideals in type A at all levels]{Maximal Ideals of Affine Vertex Algebras in Type A at All Levels}
\author{Sihai Jin}
\address{School of Mathematics, Sichuan University, Chengdu, China}
\email{2294169612@qq.com}
\date{}
\begin{document}
\begin{abstract}
We classify minimal generating families of affine singular highest-weight
vectors for the maximal proper graded ideals of $V^k(\mathfrak{sl}_n)$
for all $n\geq2$ and $k\in\mathbb C$. The main contribution is a
uniform classification of the full generating families at
$k=-n+p/q$, where $n\geq4$, $2\leq p\leq n-2$ and $(p,q)=1$,
a range containing previously settled special cases.
Beyond the known classification of lowest-degree singular vectors,
we determine all necessary higher-degree generators and prove that the
listed vectors exhaust a minimal generating family. We determine their
finite highest weights and conformal degrees and prove uniqueness up to
scalar at noncritical levels. At noncritical levels at most three such generators are needed,
and this bound is sharp. At the critical level, the Feigin--Frenkel and Frenkel--Gaitsgory
theorems give $n-1$ vertex-algebra ideal generators of degrees $2,\ldots,n$,
whereas affine-module generation requires infinitely many.
At noncritical levels, Lie algebra homology reduces the problem to
Kazhdan--Lusztig $\mu$-coefficients in the singular vacuum block.
A common sequence of right star operations reduces the computation to
canonical traces on at most three two-sided cells; a Bruhat antichain
property permits lifting the resulting classes to singular vectors.
\end{abstract}
\maketitle

\section{Introduction}\label{sec:introduction}

\subsection{The main theorem}
Let $\g$ be a simple complex Lie algebra and let $k\in\mathbb C$.
The universal affine vertex algebra $V^k(\g)$ has a unique
maximal proper graded ideal
$N_k=\ker\bigl(V^k(\g)\longrightarrow L_k(\g)\bigr),$
where $L_k(\g)$ is its simple quotient. At nonnegative integral levels the vacuum integrability relation
provides a single singular generator. At non-admissible levels the
lowest nonzero homogeneous component need not generate $N_k$.
We classify minimal families of homogeneous affine singular highest-weight
vectors (annihilated by positive current modes and positive horizontal root
spaces) generating $N_k$ as a vertex-algebra ideal in type $A$.
We use loop degree, which agrees with conformal degree away from the
critical level. By Gorelik--Kac \cite[Theorem~0.2.1]{GK}, a nonzero
maximal ideal at noncritical level requires
$k=-n+\frac pq,\qquad p,q\in\mathbb Z_{>0},\qquad (p,q)=1.$
Our main theorem treats $n\geq4$, $2\leq p<n$, giving a uniform
classification of the full minimal generating families throughout
$2\leq p\leq n-2$ and recovering the known case $p=n-1$.
The remaining noncritical cases follow from simplicity and admissible
representation theory; the critical case follows from the center and
restricted vacuum module theorems \cite{FFcritical,FGcritical,AraCritical}.

The problem also arises in the Arakawa--Moreau conjecture in types
$D$ and $E$ \cite{AM,Jin}. In type $A$, besides the results at $k=-1$,
Arakawa and Moreau \cite[Theorem~8.2]{AMSheets} proved that, for
$m\geq2$, the maximal ideal of $V^{-m}(\mathfrak{sl}_{2m})$ is generated
by a singular vector of finite highest weight $\theta$ and degree~$2$.
This is the case $(n,p,q)=(2m,m,1)$ of our theorem. Their subsequent
corrigendum \cite{AMSheetsCorr} concerns the associated schemes and
singular supports; the ideal-generation result of Theorem~8.2 is not
among the statements corrected there. Adamovi\'c, Per\v{s}e and
Vukorepa \cite{APV4,APV6} treat $k=-(n+1)/2$ for $n=4,6,8$.
Jiang and Song \cite[Theorems~3.10 and~3.11 in the arXiv version]{JSAV}
collect the known results at $k=-1$ and establish generation at
$p=n-1$, $q\geq2$, including the two-generator case of
$\mathfrak{sl}_3$. Thus the range $2\leq p\leq n-2$ contains earlier
results, rather than consisting entirely of previously untreated levels.

A particularly relevant result is Jiang and Song's classification
\cite[Theorem~1.1]{JS} of the weights and multiplicities of singular
highest-weight vectors in the lowest nonzero degree in type $A$.
The lowest-degree part of our table recovers their list. The question
addressed here is different: which singular vectors are required to
generate the whole maximal ideal? In general the lowest-degree vectors
are not sufficient. Our contribution is the classification of the full
graded space of ideal coinvariants, the identification of every necessary
higher-degree generator, and the proof that no further generators are
required. This also gives a uniform sharp bound on the size of a minimal
family of affine singular highest-weight generators.

Adamovi\'c, Dai and Sun \cite[Theorem~3.1 and Section~3]{ADS} use
Fiebig's block equivalence for denominator reduction in quasi-lisse
classification, including compatibility with parabolic Wakimoto modules
and vacuum maps. We use the integral-root correspondence to compute
graded ideal coinvariants, including higher-degree generators, by inverse
spherical Kazhdan--Lusztig theory, and prove the existence of singular
lifts.

To formulate the answer, set
\[
 \un=\g\otimes t^{-1}\mathbb C[t^{-1}],\qquad
 Q_k=N_k/\un N_k.
\]
By graded PBW induction, horizontal submodules of $N_k$ whose images
span $Q_k$ generate $N_k$ over $U(\un)$.

Write $\omega_1,\ldots,\omega_{n-1}$ for the fundamental weights of
$\mathfrak{sl}_n$ and $\theta=\omega_1+\omega_{n-1}$ for its highest
root. For a dominant integral weight $\nu$, denote by $E_\nu[d]$ the
irreducible finite-dimensional module of highest weight $\nu$, placed
in degree $d$. At the critical level this means loop degree, not
an eigenvalue of a Sugawara conformal operator.

\begin{theorem}\label{thm:main}
Let $n\geq4$ and $k=-n+p/q$, where $p,q$ are positive coprime integers.
If $2\leq p<n$, write $n=mp+r$ with $0\leq r<p$. Then $Q_k$ is the
direct sum of the modules $E_\nu[d]$ specified in the following table,
with one summand for each row whose condition is satisfied:
\[
\begin{array}{@{}lll@{}}
\toprule
\text{Condition} & \text{Highest weight }\nu & \text{Conformal degree }d\\
\midrule
0\leq r\leq p-2 & \omega_{r+1}+\omega_{n-r-1} & m(r+1)q\\
2\leq r\leq p-1 & (p-r+1)\theta & (m+1)(p-r+1)q\\
r=p-1 & \omega_1+\omega_{p-1}+\omega_{n-p} & (n-p+2)q\\
r=p-1 & \omega_p+\omega_{n-p+1}+\omega_{n-1} & (n-p+2)q\\
\bottomrule
\end{array}
\]
Each summand occurs with multiplicity one. For each listed pair
$(\nu,d)$, there is an affine singular highest-weight vector
$v_{\nu,d}\in N_k[d]$ of finite weight $\nu$, unique up to nonzero
scalar, whose image in $Q_k$ is nonzero. These vectors generate $N_k$
as a vertex-algebra ideal. Their number is the minimum among all
generating families of affine singular highest-weight vectors.

For $p=1$, the universal affine vertex algebra is simple. For $p\geq n$,
\[
 Q_k\cong E_{(p-n+1)\theta}[(p-n+1)q],
\]
and the maximal ideal is generated by a single affine singular vector
of this weight and degree, unique up to nonzero scalar.
\end{theorem}

For $2\leq p<n$, the minimum number of affine singular highest-weight
generators is
\[
 s(n,p)=\mathbf 1_{\{r\leq p-2\}}
       +\mathbf 1_{\{r\geq2\}}
       +2\mathbf 1_{\{r=p-1\}}\leq3,
\]
where $\mathbf 1_A$ denotes the indicator of a condition $A$. Equality
holds precisely when $p\geq3$ and $r=p-1$. When $p=2$, this minimum
is one for even $n$ and two for odd $n$. The finite highest weights
are determined by the numerator, while the denominator rescales all
conformal degrees by the same factor.

The following examples show that higher-degree generators can be
necessary and that the bound of three is attained.

\begin{corollary}\label{cor:counter}
Let $k=-6+4/q$ with $(4,q)=1$. Then
\[
 Q_k\cong E_{2\omega_3}[3q]\oplus E_{3\theta}[6q].
\]
In particular, the ideal generated by the lowest nonzero homogeneous
component of $N_k$ is strictly contained in $N_k$.
\end{corollary}
\begin{proof}
Here $n=6$, $p=4$, $m=1$, and $r=2$. The first two rows of the table
apply. The component of degree $3q$ is the lowest nonzero homogeneous
component of $N_k$, by graded PBW induction, and is annihilated by the
positive current modes. Its current-generated submodule is its
$U(\un)$-span. The degree-$6q$ summand of $Q_k$ cannot be in the image
of this submodule, so the inclusion is strict.
\end{proof}

For $\mathfrak{sl}_5$ at $k=-5+3/q$ with $(3,q)=1$, the theorem gives
\[
 Q_k\cong E_{2\theta}[4q]
 \oplus E_{\omega_1+2\omega_2}[4q]
 \oplus E_{2\omega_3+\omega_4}[4q].
\]
The three lowest-degree singular weights and their multiplicities were
already determined in \cite[Theorem~1.1(3)]{JS}. The assertion here is
that these three singular vectors generate the entire maximal ideal,
with no additional generators in higher degrees. Thus $s(5,3)=3$,
with all three affine singular highest-weight generators in degree $4q$. Write $v_1,v_2,v_3$ for these vectors in
the displayed order. Their sum is a single homogeneous ideal generator.
Indeed, the Cartan zero mode $H=\alpha_1^\vee(0)$ acts on the three
vectors with eigenvalues $2,1,0$, respectively. Interpolation in $H$
recovers each $v_i$ from their sum.

The distinction between lowest-degree singular vectors and a complete
minimal generating family is particularly visible for $\mathfrak{sl}_8$
at $k=-8+3/q$ with $(3,q)=1$. Here Theorem~\ref{thm:main} gives
\[
 \begin{aligned}
 Q_k\cong {}& E_{2\theta}[6q]
 \oplus E_{\omega_1+\omega_2+\omega_5}[7q]\\
 &\oplus E_{\omega_3+\omega_6+\omega_7}[7q].
 \end{aligned}
\]
The lowest-degree vector, of weight $2\theta$ and degree $6q$, is
already covered by \cite[Theorem~1.1(5)]{JS}. The two degree-$7q$
summands give further necessary singular highest-weight generators.
Indeed, the ideal generated by the lowest-degree horizontal module is
its $U(\un)$-span, as in Corollary~\ref{cor:counter}, and its image in
$Q_k$ has no component of degree $7q$. The same distinction applies to
Corollary~\ref{cor:counter}: the weight $2\omega_3$ in degree $3q$ is
covered by \cite[Theorem~1.1(6)]{JS}, whereas our theorem identifies
$3\theta$ in degree $6q$ as a necessary additional generator.

\begin{corollary}[Classification at all noncritical levels]\label{cor:all-noncritical}
Let $n\geq2$ and $k\ne-n$, and let $s_{n,k}$ be the minimum number of
homogeneous affine singular highest-weight generators of $N_k$.
If $k+n\notin\mathbb Q_{>0}$ or $k+n=1/q$ ($q\in\mathbb Z_{>0}$), then
$N_k=Q_k=0$ and $s_{n,k}=0$. For $k+n=p/q>0$ in lowest terms,
Theorem~\ref{thm:main} and its formula for $s(n,p)$ apply unchanged
in all ranks, with $s_{n,k}=1$ when $p\geq n$. In particular, for
$n=3$, $p=2$ and $q$ odd,
\[
 Q_k\cong E_{3\omega_1}[3q]\oplus E_{3\omega_2}[3q],\qquad s_{3,k}=2.
\]
Each listed pair has a singular representative unique up to scalar,
and these form a minimal generating family. Thus $s_{n,k}\leq3$, with
equality precisely when $k+n=p/q$, $3\leq p<n$ and $n\equiv-1\pmod p$.
\end{corollary}
\begin{proof}
For simply-laced $\mathfrak{sl}_n$, the criterion of
Gorelik--Kac \cite[Theorem~0.2.1]{GK} states that, away from the
critical level, $V^k(\mathfrak{sl}_n)$ is not simple precisely when
$k+n=p/q$ with positive coprime integers $p,q$ and $p\geq2$.
This proves the simplicity assertion. For $n\geq4$ the remaining claims are
Theorem~\ref{thm:main}.

For $n=2,3$ and $p\geq n$, the integrability vector
$e_\theta(-1)^{p-n+1}\mathbf1$ at denominator one generates the ideal.
Its horizontal module is the entire lowest nonzero component by PBW,
so maps isomorphically onto the coinvariants and has a unique
highest-weight line. Theorem~\ref{thm:cat-denominator} transports this
statement to $q$, multiplying the degree by $q$.

The remaining case is $n=3$, $p=2$, $q$ odd. By
\cite[Theorems~3.10(1), (3) and 3.11(1) in the arXiv version]{JSAV},
two affine singular vectors of weights $3\omega_1,3\omega_2$ in degree
$3q$ generate the ideal. PBW expresses it as the $U(\un)$-span of
their nonisomorphic irreducible horizontal modules; their direct sum
is the lowest component and maps isomorphically onto $Q_k$. Both
highest-weight lines are unique and both generators are necessary.
These agree with the last two rows of the table for $m=r=1$.
The formula and equality case for $s_{n,k}$ follow.
\end{proof}

Minimality here concerns affine singular highest-weight generators,
not arbitrary ideal generators. At critical level, affine-module and
vertex-algebra ideal generation differ (Theorem~\ref{thm:critical}).
Corollary~\ref{cor:all-levels} combines both cases. We do not classify
all singular vectors or all modules of the simple quotient.

\subsection{The Kazhdan--Lusztig support problem}
The main theorem is a consequence of a support classification in the
affine symmetric group and a lifting theorem in parabolic category
$\OO$. We explain the relation between these two problems.

By Proposition~\ref{prop:cat-homology}, $Q_k\cong H_1(\un,L_k(\g))$.
First extensions and Gruber's formula \cite{Gruber}, together with
Fiebig's block equivalence \cite[Theorem~4.1]{Fiebig}, give
\eqref{eq:cat-final-reduction}: the multiplicities at shifted level $p/q$
are ordinary Kazhdan--Lusztig $\mu$-coefficients at denominator one,
with unchanged weights and degrees multiplied by $q$.

Let $g$ be the inverse vacuum label and $c_\nu$ the inverse regular
parabolic label attached to a dominant weight $\nu$ (Section~3).
Regularity refers to the double coset, not the singular vacuum weight.
Write $\mathcal S_{n,p}$ for the weights in the applicable rows of
Theorem~\ref{thm:main}. Theorem~\ref{thm:s9-global-KL} proves that
$\mu(g,c_\nu)=1$ for $\nu\in\mathcal S_{n,p}$ and zero for all other
nonvacuum regular inverse labels, without any length bound.

A common sequence of right stars reduces the problem to the canonical
trace \eqref{eq:s5-trace-target}. Lusztig's trace bound \cite{Lusztig}
leaves at most three cells, listed in \eqref{eq:s5-three-partitions}. The adjacent
cells are handled by distinguished involutions and Robinson--Schensted
insertion \cite{CPY,KP}; the main cell by the first-order Plancherel
correction and relative Satake theory \cite{CLGLP}. A Bruhat antichain
and standard filtrations of projective covers \cite{BS,Gruber} then
permit singular lifting; PBW and block equivalence give minimal generation.

\subsection{Organization of the paper}
Sections~2--3 establish the homological reduction and affine-window
model, Sections~4--5 reduce the coefficients to canonical traces, and
Sections~6--7 determine their support. Section~8 proves singular lifting
and the main theorem. Section~9 completes the classification at critical
level; Appendix~\ref{app:combinatorics} contains auxiliary insertion and
double-coset calculations.

\section{Homological reduction}\label{sec:cat}

We reduce $Q_k$ to first extensions (for any simple $\g$), compare denominators in simply-laced type, and identify the integral type-$A$ multiplicities with ordinary KL coefficients. These reductions are independent of the support classification.

\subsection{The parabolic vacuum block}\label{subsec:parabolic}
Let $\g$ be a finite-dimensional simple complex Lie algebra, with
Cartan subalgebra $\mathfrak h$, positive roots $\Delta_+$, Weyl vector
$\rho$ and dual Coxeter number $h^\vee$. Normalize the invariant form so
that long roots have squared length $2$. Write
\[
 \gh=\g[t,t^{-1}]\oplus\mathbb CK\oplus\mathbb CD,
 \qquad [D,x\otimes t^j]=j(x\otimes t^j),
\]
\[
 \un=\g\otimes t^{-1}\mathbb C[t^{-1}],\qquad
 \up=\g\otimes t\mathbb C[t].
\]
The conformal grading on the vacuum module is the negative of the
$D$-grading. Throughout this section we assume
\[
 k+h^\vee=p/q>0,\qquad p,q\in\mathbb Z_{>0},\qquad (p,q)=1,
\]
and use $k_1=-h^\vee+p$ and $k_q=-h^\vee+p/q$ when distinguishing
the two levels.

Let $J$ be the horizontal simple system. Denote the ordinary category
$\OO$ block of $k\Lambda_0$ by $\mathcal B_k$ and its full subcategory
of $J$-integrable objects by $\PP_k$. Category $\OO$ has finite-dimensional weight spaces and support in a finite union of downward cones, as in \cite{Gruber}. The corresponding locally Borel-finite block $\mathcal B_k^{\mathrm{lf}}$ of \cite{Fiebig} does not require finite-dimensional weight spaces. The inclusion $\mathcal B_k\subset\mathcal B_k^{\mathrm{lf}}$ is full and extension closed (by exactness on weight spaces and the support condition), so first Yoneda extensions are unchanged. For a dominant integral finite
weight $\nu$ and an integer $d\geq0$, write
\[
 \gamma=(\nu,d),\qquad \widehat\gamma=k\Lambda_0+\nu-d\delta.
\]
When $\widehat\gamma$ belongs to the vacuum block, let
$\Delta_k^J(\gamma)$ denote the parabolic Verma module induced from
$E_\nu$, with $\up$ acting trivially and $D$ acting by $-d$. Its
restricted Chevalley dual is denoted by $\nabla_k^J(\gamma)$.
We write $M_k(\gamma)$ and $\nabla_k(\gamma)$ for the ordinary
Verma and costandard modules, respectively. In particular,
\[
 V^k(\g)=\Delta_k^J(0,0),\qquad L_k(\g)=\operatorname{hd}V^k(\g).
\]
All Hom and Ext groups are taken at fixed level, with the action of
$D$ included. When no confusion can arise we omit $\g$ from the
notation for the vacuum modules.

\begin{lemma}\label{lem:positive-degree}
Every $J$-dominant label $(\nu,d)$ in the vacuum block satisfies
\begin{equation}\label{eq:cat-sugawara}
 2(k+h^\vee)d=(\nu,\nu+2\rho).
\end{equation}
In particular, every nonvacuum $J$-dominant label has $d>0$.
\end{lemma}
\begin{proof}
The shifted affine quadratic form is invariant under the integral
Weyl group dot action. Comparing its values at $k\Lambda_0$ and
$\widehat\gamma$ gives \eqref{eq:cat-sugawara}. The finite form is
positive definite on the real weight space, so for dominant $\nu$
the right-hand side is nonnegative and vanishes only for $\nu=0$.
Since $k+h^\vee>0$, degree zero occurs only for the vacuum label.
\end{proof}

\subsection{Coinvariants and first homology}\label{subsec:homology}
\begin{proposition}
\label{prop:cat-homology}
There is a natural isomorphism of graded $\g$-modules
\begin{equation}\label{eq:cat-homology}
 Q_k=N_k/\un N_k\cong H_1(\un,L_k).
\end{equation}
A graded $\g$-stable subspace of $N_k$ generates $N_k$ over $U(\un)$
if and only if its image spans $Q_k$.
\end{proposition}
\begin{proof}
PBW identifies $V^k$ with the free left $U(\un)$-module of rank one. Thus $H_i(\un,V^k)=0$ for $i>0$, and $H_0(\un,V^k)\to H_0(\un,L_k)$ is an isomorphism of one-dimensional vacuum spaces. The homology sequence of $0\to N_k\to V^k\to L_k\to0$ yields \eqref{eq:cat-homology}, compatibly with grading and horizontal action. If $M$ is the $U(\un)$-span of representatives spanning $Q_k$, then $N_k=M+\un N_k$. Since $\un$ has positive degrees and $N_k[0]=0$, induction on degree gives $M=N_k$. The converse is immediate.
\end{proof}

\subsection{First extensions and generator multiplicities}\label{subsec:first-ext}
To compute the multiplicities, we pass to first extensions. Write $\mathsf D$ for restricted
Chevalley duality, which exchanges positive and negative currents.

\begin{proposition}\label{prop:cat-ext}
For every nonvacuum $J$-dominant vacuum-block label $\gamma=(\nu,d)$,
\begin{equation}\label{eq:cat-ext}
 [Q_k[d]:E_\nu]=\dim\Ext^1_{\PP_k}
 \bigl(L_k,\nabla_k^J(\gamma)\bigr).
\end{equation}
Every irreducible summand of $Q_k$ is detected by this formula.
\end{proposition}
\begin{proof}
Put $C=\nabla_k^J(\gamma)$. By Lemma~\ref{lem:positive-degree}, $C$ starts in degree $d>0$. Thus $\Hom(V^k,C)=0$; any extension of $V^k$ by $C$ splits, since the unique degree-zero vacuum lift is $\g$-trivial and killed by $\up$, and hence defines a section by induction. In particular $\Ext^1_{\PP_k}(V^k,C)=0$.

The long exact sequence obtained by applying $\Hom_{\PP_k}(-,C)$ to
the vacuum sequence now yields
\begin{equation}\label{eq:cat-ext-hom}
 \Ext^1_{\PP_k}(L_k,C)\cong\Hom_{\PP_k}(N_k,C).
\end{equation}
Duality and parabolic induction give natural isomorphisms
\begin{align*}
 \Hom_{\gh}(N_k,\nabla_k^J(\gamma))
 &\cong\Hom_{\gh}(\Delta_k^J(\gamma),\mathsf D N_k)\\
 &\cong\Hom_{\g}(E_\nu,(\mathsf D N_k)^{\up}[d]).
\end{align*}
The last invariant space is $\mathsf D(Q_k[d])$: annihilation by $\up$ is dual to quotienting by $\un N_k$. Finite Chevalley duality fixes the simple $\g$-module types, giving \eqref{eq:cat-ext}. Conversely, an $E_\nu$ summand in $Q_k[d]$ yields by the same adjunction a nonzero map to $\nabla_k^J(\nu,d)$ in the ambient category. Block decomposition forces this label into the vacuum block, and $d>0$ since $N_k[0]=0$.
\end{proof}

\subsection{The linear term of the inverse-spherical polynomial}
\label{subsec:inverse-spherical}
We now take $\g=\mathfrak{sl}_n$ at integral shifted level
$k_1=-n+p$, in the non-admissible range $2\leq p<n$ studied below.
We use the affine permutation model of Section~3: $g$ denotes the
vacuum permutation, $I=L(g)$ its left descent set, $u=w_I$ the
longest element of $W_I$, and $c=c_\nu$ a regular inverse label.
Thus the ordinary parabolic labels are $y=g^{-1}$ and $x=c^{-1}$,
with respect to a dot-dominant reference weight $\Lambda^+$ in the block.

Our Hecke normalization is
\[
 (T_s-h^{-1})(T_s+h)=0,\qquad C_s=T_s+h.
\]
Let $h_{a,b}(h)$ denote the coefficient of $T_a$ in $C_b$. For
$a<b$ put $\mu(a,b)=[h]h_{a,b}(h)$ and extend symmetrically to
comparable pairs, with value zero for equal or incomparable pairs.

\begin{proposition}\label{prop:cat-gruber}
For a nonvacuum regular inverse label $c=c_\nu$ with parabolic label
$(\nu,d)$ at level $k_1$, one has
\begin{equation}\label{eq:cat-gruber}
 \dim\Ext^1_{\PP_{k_1}}(L_{k_1},\nabla_{k_1}^J(\nu,d))
 =[h]m_I^{uc,ug}(h)=\mu(g,c),
\end{equation}
where $m_I^{b,a}$ denotes the inverse spherical polynomial in
Gruber's notation, with $a\leq b$.
\end{proposition}
\begin{proof}
Gruber's positive-level formula \cite[Theorem~3.3]{Gruber}, in which the inverse spherical polynomial is denoted by $m_I^{b,a}$, gives
\[
 \sum_{i\geq0}\dim\Ext^i_{\PP_{k_1}}
 (L_{y\cdot\Lambda^+},\nabla^J_{x\cdot\Lambda^+})h^i
 =m_I^{u x^{-1},u y^{-1}}(h)
 =m_I^{uc,ug}(h).
\]
It remains to compare its linear term with that of the ordinary
Kazhdan--Lusztig polynomial. For minimal left $W_I$-representatives,
the direct and inverse spherical transitions are
\begin{align*}
 \underline M_b&=\sum_{a\leq b}m^I_{a,b}(h)M_a,\\
 M_b&=\sum_{a\leq b}(-1)^{\ell(b)+\ell(a)}
             m_I^{b,a}(h)\underline M_a.
\end{align*}
The spherical embedding into $C_u\mathcal H$ identifies
$m^I_{a,b}=h_{ua,ub}$ \cite[Appendix~A]{Gruber}. In particular,
all off-diagonal entries of the direct transition matrix belong to
$h\mathbb Z[h]$. Modulo $h^2$, inversion of this unitriangular
matrix negates its off-diagonal entries: contributions through any
strictly intermediate index have order at least two. Therefore
for $a<b$,
\begin{equation}\label{eq:cat-inverse-linear}
 [h]m_I^{b,a}
 =(-1)^{\ell(b)-\ell(a)+1}[h]m^I_{a,b}.
\end{equation}
Ordinary KL parity makes the linear coefficient zero when
$\ell(b)-\ell(a)$ is even; when it is odd the sign in
\eqref{eq:cat-inverse-linear} is positive. It follows that
\[
 [h]m_I^{b,a}=[h]m^I_{a,b}.
\]
The two coefficients also vanish for incomparable indices. For completeness, the reverse strict order $c<g$ cannot occur:
then $x<y$, and the dot action on the dot-dominant reference weight
would give $x\cdot\Lambda^+-y\cdot\Lambda^+$ in the nonnegative
span of the positive integral simple roots. Its $D$-coordinate
would be nonnegative, contradicting the strictly positive degree
of the nonvacuum label in Lemma~\ref{lem:positive-degree}.
If $g<c$, left multiplication by $u$ on the longest left
$W_I$-representatives preserves their order, so we may apply the
identity to $a=ug$ and $b=uc$. Using $u^2=1$ gives
$[h]h_{g,c}=\mu(g,c)$. If $g$ and $c$ are incomparable, both
coefficients vanish by the same parabolic Bruhat order property.
\end{proof}

\subsection{Comparison with the integral shifted level}\label{subsec:denominator}
The following extends the simply-laced block comparison of \cite[Section~3.1, (3.2)--(3.3)]{ADS}, based on \cite[Theorem~4.1]{Fiebig}, to the parabolic costandards and singular maps needed here.

\begin{theorem}
\label{thm:cat-denominator}
Suppose that $\g$ is simply laced. There is a labelled exact equivalence
\[
 \mathcal F_q:\mathcal B_{k_1}^{\mathrm{lf}}
 \xrightarrow{\sim}\mathcal B_{k_q}^{\mathrm{lf}}
\]
which sends $(\nu,d)$ to $(\nu,qd)$ and identifies the corresponding
parabolic standards, costandards, vacuum simples and vacuum kernels.
In particular,
\begin{align}
 \dim\Ext^1_{\PP_{k_1}}(L_{k_1},\nabla^J_{k_1}(\nu,d))
 &=\dim\Ext^1_{\PP_{k_q}}(L_{k_q},\nabla^J_{k_q}(\nu,qd)),
 \label{eq:cat-denom-ext}\\
 [Q_{k_q}[qd]:E_\nu]&=[Q_{k_1}[d]:E_\nu].
 \label{eq:cat-denom-Q}
\end{align}
The homogeneous summands of $Q_{k_q}$ have degrees divisible by $q$.
The equivalence also preserves the spaces of parabolic singular maps
into the vacuum kernel and the joint generation property of any finite
family of such maps.
\end{theorem}
\begin{proof}
\smallskip\noindent\emph{Integral root systems and labels.}
Following \cite[Section~3.1]{ADS}, in simply-laced type the shifted vacuum pairing with the real coroot
of $\alpha+j\delta$ at level $k_q$ is
\[
 \langle\rho,\alpha^\vee\rangle+jp/q.
\]
Coprimality of $p,q$ implies that the integral real roots are exactly
$\alpha+qj\delta$, for $\alpha$ a finite root and $j\in\mathbb Z$.
The positive-root-preserving correspondence
$\alpha+j\delta\mapsto\alpha+qj\delta$ identifies the based integral
Coxeter systems and fixes the horizontal simple reflections.
In affine weight coordinates set $\phi_q(\nu,d)=(\nu,qd)$ from level
$k_1$ to level $k_q$, and put
$A=\langle\nu+\rho,\alpha^\vee\rangle+jp$.
The dot reflections in the corresponding integral roots act by
\[
 \begin{array}{rcl}
 (\nu,d)&\longmapsto&(\nu-A\alpha,d+jA),\\
 (\nu,qd)&\longmapsto&(\nu-A\alpha,qd+qjA).
 \end{array}
\]
Thus $\phi_q$ intertwines the integral dot reflections and sends vacuum
to vacuum. It gives an equivariant bijection of the two vacuum orbits
and preserves horizontal dominance.

Choose the denominator-one representative with shifted finite part $\eta=\nu+\rho$ in the closed level-$p$ alcove. Horizontal pairings are unchanged by $\phi_q$, and the remaining integral simple coroot $qK-\theta^\vee$ (where $\theta$ is the highest root) at level $k_q$ has pairing
\[
 q(k_q+h^\vee)-\langle\eta,\theta^\vee\rangle=p-\langle\eta,\theta^\vee\rangle\ge0,
\]
identical to that at level $k_1$. Both representatives are dot-dominant, hence highest in their linkage classes; their stabilizers are identified finite parabolics (the walls through a point of the positive-level alcove form a proper subset). Noncriticality and these identifications give Fiebig's labelled exact equivalence of locally Borel-finite blocks, preserving Vermas and simple heads \cite[Theorem~4.1]{Fiebig}; see also \cite[Section~3.1]{ADS}.

\smallskip\noindent\emph{Parabolic standards and costandards.}
For a $J$-dominant label $\gamma$, the standard module is the quotient
in the presentation
\begin{equation}\label{eq:cat-parabolic-presentation}
 \bigoplus_{i\in J}M_k(s_i\cdot\gamma)
 \xrightarrow{\ \sum_i\iota_i\ }M_k(\gamma)
 \longrightarrow\Delta_k^J(\gamma)\longrightarrow0.
\end{equation}
Here $s_i\cdot\gamma$ abbreviates the label of $s_i\cdot\widehat\gamma$,
and $\iota_i$ is the Verma embedding generated by
$f_i^{\langle\nu,\alpha_i^\vee\rangle+1}v_\gamma$.
The horizontal simple reflections are fixed and the relevant Verma Hom
spaces are one-dimensional. Thus the equivalence takes each $\iota_i$
to a nonzero scalar multiple of the corresponding embedding. Exactness
identifies the cokernels in \eqref{eq:cat-parabolic-presentation}.

For costandards, one need not assume that $\mathcal F_q$ commutes with
a chosen restricted duality. Dualizing the presentation within each
ordinary block gives
\begin{equation}\label{eq:cat-parabolic-dual-kernel}
 0\longrightarrow\nabla_k^J(\gamma)\longrightarrow\nabla_k(\gamma)
 \xrightarrow{\ (\iota_i^\vee)_i\ }
 \bigoplus_{i\in J}\nabla_k(s_i\cdot\gamma).
\end{equation}
Ordinary costandards are characterized intrinsically as injective hulls of $L_x$ in the subcategory with simple subquotient labels $y\geq_{\rm Br}x$ (positive-level convention). Indeed, linkage puts the costandard there, and every object of this subcategory has weights $\leq\widehat\gamma_x$: a weight vector outside that cone generates a finite-dimensional Borel module with a highest-weight vector outside it, whose cyclic module has a simple quotient with that highest weight, contradicting the label restriction. On this subcategory, coinduction identifies $\Hom(-,\nabla_k(x))$ with the exact functor $M\mapsto(M_{\widehat\gamma_x})^*$. The socle $L_x$ is essential by duality from the unique simple Verma head and finite-dimensional weight spaces. The labelled equivalence therefore preserves ordinary costandards. Full faithfulness and one-dimensionality of the corresponding Hom spaces identify the dual arrows up to nonzero scalars; exactness then identifies their common kernel in \eqref{eq:cat-parabolic-dual-kernel}.

\smallskip\noindent\emph{First extensions and singular maps.}
The $J$-integrable subcategory of $\mathcal B_k$ is extension closed: for each $i\in J$, a sufficiently high power of $f_i$ sends a vector into the subobject and a further power kills it; the positive generators are already locally nilpotent. Hence for $J$-integrable $A,B$,
\begin{equation}\label{eq:cat-ambient-ext}
 \Ext^1_{\PP_k}(A,B)\cong\Ext^1_{\mathcal B_k}(A,B).
\end{equation}
Passing to the extension-closed larger blocks, applying $\mathcal F_q$, and returning to the finite-weight-space categories proves \eqref{eq:cat-denom-ext}. Exactness identifies the vacuum standard, its simple head and kernel; Proposition~\ref{prop:cat-ext} yields \eqref{eq:cat-denom-Q}, and the label bijection gives degree divisibility.

Finally, full faithfulness identifies
\[
 \Hom_{\gh}(\Delta^J_{k_1}(\nu,d),N_{k_1})
 \cong\Hom_{\gh}(\Delta^J_{k_q}(\nu,qd),N_{k_q}).
\]
Such maps are equivalent to affine singular highest-weight vectors
of the indicated weight and degree, including the zero vector.
Exact equivalences preserve images and finite sums of subobjects,
and therefore preserve the assertion that the sum of the images is
the whole kernel. This proves the generation statement.
\end{proof}

\begin{remark}
Unlike the quasi-lisse comparison of \cite[Theorem~3.1]{ADS}, this concerns graded ideal coinvariants and generation by singular maps. It identifies labelled modules and maps, not vertex-algebra structures or explicit transported vectors, and compares only first Ext groups between the parabolic and ordinary categories.
\end{remark}

Propositions~\ref{prop:cat-ext} and \ref{prop:cat-gruber}, together
with Theorem~\ref{thm:cat-denominator}, give the reduction formula. For $\g=\mathfrak{sl}_n$,
$2\leq p<n$, and a nonvacuum regular inverse label $c_\nu$ with
integer-model degree $d$,
\begin{equation}\label{eq:cat-final-reduction}
 [Q_{k_q}[qd]:E_\nu]=\mu(g,c_\nu),\qquad
 d=\frac{(\nu,\nu+2\rho)}{2p}.
\end{equation}
Every summand of $Q_{k_q}$ arises in this way. Sections~3--7
classify the nonzero coefficients in the integral affine Weyl group;
Section~8 proves the existence of singular representatives.

\section{The singular affine vacuum block}\label{sec:windows}

Specialize to $\g=\mathfrak{sl}_n$, $n\ge4$, at integral shifted level $2\le p<n$, and write
\begin{equation}\label{eq:division-np}
 n=mp+r,\qquad m\geq1,\qquad 0\leq r<p.
\end{equation}
By Section~\ref{sec:cat}, this integral model suffices for the KL computation. We parametrize its regular labels and establish the spacing needed in Section~4.

\subsection{The affine permutation for the inverse vacuum label}\label{subsec:affine-windows}
Realize $W=\widetilde S_n$ as the group of bijections of $\mathbb Z$
satisfying
\begin{equation}\label{eq:affine-window-normalization}
 w(i+n)=w(i)+n,\qquad
 \sum_{i=0}^{n-1}w(i)=\frac{n(n-1)}2.
\end{equation}
We compose permutations as functions and use the zero-based window
$[w(0),\ldots,w(n-1)]$. The simple reflection $s_i$ exchanges the
positions $i-1$ and $i$ and all their translates by $n$. Indices on
simple reflections are read modulo $n$. Denote the left and right
descent sets by $L(w)$ and $R(w)$. Thus
\[
 s_i\in R(w)\iff w(i-1)>w(i),\qquad
 L(w)=R(w^{-1}).
\]
The horizontal simple system is $J=\{s_1,\ldots,s_{n-1}\}$.

For $0\leq t<p$, introduce
\begin{equation}\label{eq:block-parameters}
 \ell_t=m+\mathbf1_{\{t<r\}},\qquad
 B_t=mt+\min(t,r),\qquad E_t=B_t+\ell_t-1.
\end{equation}
The intervals $[B_t,E_t]$ partition $[0,n-1]$; the length $\ell_t$
is the number of indices in $[0,n-1]$ congruent to $t$ modulo $p$.
Set
\begin{equation}\label{eq:vacuum-K}
 K=-\sum_{i=0}^{n-1}\left\lfloor\frac{i}{p}\right\rfloor
   =-\sum_{t=0}^{p-1}\binom{\ell_t}{2}.
\end{equation}
Here and in the combinatorial sections $K$ denotes this integer,
not the central element of the affine Lie algebra.

\begin{definition}\label{def:balanced-vacuum}
Define the affine permutation $g$ by the window formula
\begin{equation}\label{eq:balanced-vacuum}
 g(ap+t)=an+B_t+a+K,
 \qquad 0\leq t<p,\quad 0\leq a<\ell_t,
\end{equation}
extended to $\mathbb Z$ by $n$-periodicity in the sense of
\eqref{eq:affine-window-normalization}.
\end{definition}

\begin{lemma}\label{lem:balanced-normalization}
The window \eqref{eq:balanced-vacuum} defines an element of $W$ and
is strictly increasing on $[0,n-1]$.
\end{lemma}
\begin{proof}
The integers $B_t+a$ run once through $0,\ldots,n-1$, so the window
entries represent distinct residues modulo $n$. Their sum is
\[
 \frac{n(n-1)}2+n\left(K+\sum_{i=0}^{n-1}
 \left\lfloor\frac{i}{p}\right\rfloor\right)=\frac{n(n-1)}2.
\]
The differences between successive entries within a row of fixed
$a$ are $\ell_t>0$. At a transition from $ap+p-1$ to $(a+1)p$
inside the window, the difference is $n+1-B_{p-1}=\ell_{p-1}+1$.
\end{proof}

\subsection{Fibres of the height function and the singular stabilizer}
\label{subsec:height-fibres}
We use the height function $H:\mathbb Z\to\mathbb Z$,
defined by
\begin{equation}\label{eq:height-definition}
 H(g(i)+jn)=i+pj,\qquad 0\leq i<n,\quad j\in\mathbb Z.
\end{equation}
It is well defined by the residue property of $g$, and satisfies
$H(z+n)=H(z)+p$. The following description makes the singularity of
the block explicit.

\begin{lemma}\label{lem:height-fibres}
For $a\in\mathbb Z$ and $0\leq t<p$,
\begin{equation}\label{eq:height-fibre-interval}
 H^{-1}(ap+t)=[an+B_t+K,an+E_t+K]\cap\mathbb Z.
\end{equation}
In particular, $H$ is nondecreasing. If $I=L(g)$, then $I$ consists
of the simple reflections exchanging consecutive values in a common
fibre of $H$, and
\begin{equation}\label{eq:height-stabilizer}
 W_I=\{v\in W:H\circ v=H\}\cong\prod_{t=0}^{p-1}S_{\ell_t}.
\end{equation}
We denote its longest element by $u=w_I$.
\end{lemma}
\begin{proof}
The inverse images under $g$ of the values of height $ap+t$ are
\[
 bp+t+n(a-b),\qquad 0\leq b<\ell_t.
\]
Their images are precisely $an+B_t+b+K$. This proves
\eqref{eq:height-fibre-interval}; the intervals are consecutive and
ordered by height, including at the transition from residue $p-1$
to residue $0$ of the next period.

Within a fibre, the inverse images decrease by $n-p$ as $b$
increases. At a boundary between successive fibres, the difference
between the first inverse image in the next fibre and the last one
in the current fibre is $1+(n-p)(\ell_t-1)>0$ if $t<p-1$,
and $1+(n-p)\ell_t>0$ if $t=p-1$. This identifies $L(g)$.
The corresponding reflections generate the symmetric group on
each fibre, acting periodically on its translates. Conversely,
a height-preserving affine permutation acts in precisely this way,
which proves \eqref{eq:height-stabilizer}.
\end{proof}

Put $A(z)=n-1-H(z)$, with mean $\overline A$ on $[0,n-1]$. Choose $\Lambda^+$ at shifted level $p$ with shifted finite coordinates $(A(i)-\overline A)_i$. The shifted coordinates of $w\cdot\Lambda^+$ are $(A(w^{-1}(i))-\overline A)_i$: finite simple reflections permute adjacent coordinates and $s_0$ exchanges the extremes with shifts $\pm p$, by $A(z+n)=A(z)-p$. The sum is zero by window normalization. Monotonicity of $H$ across all boundaries gives dot-dominance, with stabilizer $W_I$ by \eqref{eq:height-stabilizer}. Since $A(g(i))=n-1-i$, the shifted finite part at $g^{-1}$ is $\rho$; choose the $\delta$-coordinate so $g^{-1}\cdot\Lambda^+=k_1\Lambda_0$.

\subsection{Regular inverse labels}\label{subsec:regular-labels}
We use the positive-level parabolic convention of
\cite[Theorem~3.3]{Gruber}. The regular $W_J$--$W_I$ double cosets
have minimal representatives $z$ with trivial parabolic
intersection $W_J\cap zW_Iz^{-1}$, and the corresponding labels
are $x=zu$.

\begin{lemma}\label{lem:labels}
The regular parabolic labels are exactly the elements $x=c^{-1}$
with $c\in W$ satisfying
\begin{equation}\label{eq:regular-window-criterion}
 c(0)<\cdots<c(n-1),\qquad I\subseteq L(c).
\end{equation}
For such a window the integers $H(c(0)),\ldots,H(c(n-1))$ are
strictly increasing.
\end{lemma}
\begin{proof}
A regular minimal double-coset representative $z$ gives $x=zu$
with $I\subseteq R(x)$ and $L(x)\cap J=\varnothing$. Conversely,
if $x$ has these descent properties, then $z=xu$ is right
$I$-minimal and left $J$-minimal. The latter follows since $z$ is
a prefix of a reduced expression for $x$. A nontrivial parabolic
intersection for $z$ would yield a simple reflection relation
$sz=zt$, with $s\in J$ and $t\in I$, and therefore a left descent
$s$ of $zu=x$, a contradiction. Inverting $x$ gives
\eqref{eq:regular-window-criterion}.

For a window satisfying \eqref{eq:regular-window-criterion}, its
heights are nondecreasing. If two entries had the same height,
they would lie in a common fibre. Within that fibre all inverse
images under $c$ decrease strictly with the numerical value, since
$I\subseteq L(c)$. This contradicts the increasing fundamental
window, proving strict increase of the heights.
\end{proof}

\subsection{Parametrization by dominant weights}
\label{subsec:weight-reconstruction}
Identify the root lattice $Q$ of $\mathfrak{sl}_n$ with the
zero-sum integer vectors in $\mathbb Z^n$. A vector $\nu\in Q$ is
dominant if $\nu_0\geq\cdots\geq\nu_{n-1}$. The regularity condition
has the following intrinsic description in terms of $\nu$.

\begin{theorem}
\label{thm:regular-parameterization}
For a dominant $\nu=(\nu_0,\ldots,\nu_{n-1})\in Q$, set
\begin{equation}\label{eq:label-heights}
 h_i=i-\nu_i,\qquad 0\leq i<n.
\end{equation}
There exists a regular inverse label with finite highest
weight $\nu$ if and only if
\begin{equation}\label{eq:residue-multiplicities}
 \#\{i:h_i\equiv t\pmod p\}=\ell_t\qquad(0\leq t<p).
\end{equation}
When this holds, the label is unique. Writing $h_i=pa_i+t_i$,
$0\leq t_i<p$, and $j_i=\#\{b<i:t_b=t_i\}$, it is given by
\begin{equation}\label{eq:label-construct}
 c_\nu(i)=na_i+B_{t_i}+j_i+K.
\end{equation}
Conversely, every regular inverse label arises in this way, with
finite highest weight
\begin{equation}\label{eq:weight-from-height}
 \nu_i=i-H(c(i)).
\end{equation}
\end{theorem}
\begin{proof}
Let $c$ be a regular inverse label and write $h_i=H(c(i))$.
Since $c(i)=g(\pi(i))+nk_i$ for some $\pi\in S_n$ and integers
$k_i$, normalization implies $\sum_i k_i=0$. Hence
$h_i=\pi(i)+pk_i$ has the required residue multiplicities and
$\sum_i h_i=\sum_i i$. The dot-action coordinates above give
\eqref{eq:weight-from-height}, and strict increase of the heights
gives $\nu_i-\nu_{i+1}=h_{i+1}-h_i-1\geq0$.

Conversely, suppose $\nu$ satisfies \eqref{eq:residue-multiplicities}.
Dominance implies strict increase of the heights. Define $c_\nu$
by \eqref{eq:label-construct}. For each residue type $t$, the ranks
$j_i$ run through $0,\ldots,\ell_t-1$, so the window entries represent
distinct residues modulo $n$. Moreover,
\[
 \sum_i a_i=\frac1p\left(\sum_i h_i-\sum_i t_i\right)
 =\sum_{i=0}^{n-1}\left\lfloor\frac{i}{p}\right\rfloor=-K.
\]
Thus the sum of the window entries is $n(n-1)/2$, and $c_\nu\in W$.
Each $c_\nu(i)$ belongs to the fibre of height $h_i$ by
\eqref{eq:height-fibre-interval}. The strict increase of the heights
therefore gives an increasing window.

For a fixed residue $t$, let $i_0<\cdots<i_{\ell_t-1}$ be the indices
with $t_{i_j}=t$. The corresponding integers $a_{i_j}$ increase
strictly. In the fibre of height $ap+t$, the inverse image of its
$j$-th element (counting from zero) is
\[
 c_\nu^{-1}(an+B_t+j+K)=i_j+n(a-a_{i_j}).
\]
The difference of successive inverse images is strictly negative:
$i_{j+1}-i_j<n$ and $a_{i_{j+1}}-a_{i_j}\geq1$. Consequently
$I\subseteq L(c_\nu)$, and Lemma~\ref{lem:labels} proves regularity.
The dot-action formula recovers the prescribed weight $\nu$.

Finally, if $c'$ is another regular inverse label with these heights,
then $H\circ c'=H\circ c_\nu$, so $c'c_\nu^{-1}\in W_I$ by
Lemma~\ref{lem:height-fibres}. Both windows are longest elements of
the same left $W_I$-coset, by their left descent sets. Uniqueness
of the longest element proves $c'=c_\nu$.
\end{proof}

\subsection{Separation and conformal degree}
\label{subsec:separation-degree}
The preceding parametrization gives the strict spacing estimate
needed for the common sequence of star operations in Section~4.

\begin{lemma}\label{lem:label-separation}
Every regular inverse label $c$ satisfies
\begin{equation}\label{eq:regular-p-gap}
 c(i+p)-c(i)>n,\qquad 0\leq i<n-p.
\end{equation}
\end{lemma}
\begin{proof}
Set $h_i=H(c(i))$. Since the heights are strictly increasing integers,
$h_{i+p}\geq h_i+p$. If the inequality is strict, the ordering of the
fibres gives $c(i+p)>c(i)+n$. If equality holds, then
$h_{i+a}=h_i+a$ for $0\leq a\leq p$. The endpoints are consecutive
occurrences of the same residue type, with quotient parameters and
ranks both differing by one. Formula~\eqref{eq:label-construct}
then gives $c(i+p)-c(i)=n+1$.
\end{proof}

The estimate is asserted only for pairs in the fundamental window.
No cross-period version is needed here. For later use, the degree of
the label is determined independently of the KL coefficients.

\begin{remark}\label{rem:label-degree}
For the regular label with finite highest weight $\nu$,
Lemma~\ref{lem:positive-degree} gives
\begin{equation}\label{eq:norm-degree}
 d(\nu)=\frac{(\nu,\nu+2\rho)}{2p}.
\end{equation}
It is integral because the label belongs to the integral affine
Weyl orbit of the vacuum. At shifted level $p/q$ the degree becomes
$q\,d(\nu)$ by Theorem~\ref{thm:cat-denominator}.
\end{remark}

\begin{example}\label{ex:regular-sl6}
Let $(n,p)=(6,4)$. Then $(\ell_0,\ell_1,\ell_2,\ell_3)=(2,2,1,1)$,
$K=-2$, and
\[
 g=[-2,0,2,3,5,7],\qquad I=\{s_1,s_5\}.
\]
The two nonvacuum weights appearing in the main theorem in this case
are reconstructed as follows:
\[
\begin{array}{c|c|c|c}
 \nu & (h_0,\ldots,h_5) & c_\nu & d(\nu)\\\hline
 2\omega_3 &(-1,0,1,4,5,6)&[-3,-2,0,5,7,8]&3\\
 3\theta &(-3,1,2,3,4,8)&[-6,1,2,3,4,11]&6
\end{array}
\]
Both windows satisfy the residue and regularity criteria. Their
nonzero Kazhdan--Lusztig $\mu$-coefficients will follow from the cell-theoretic
classification, rather than from the parametrization alone.
\end{example}

Inequality~\eqref{eq:regular-p-gap} permits the common sequence of
right star operations below.

\section{A common sequence of right star operations}\label{sec:stars}

We reduce $\mu(g,c)$ simultaneously for all regular labels to a trace coefficient by right stars.

Retain the notation $I=L(g)$, $u=w_I$, and
\begin{equation}\label{eq:star-parabolic-length}
 a_0=\ell(u)=\sum_{t=0}^{p-1}\binom{\ell_t}{2}.
\end{equation}
Throughout this section $2\leq p<n$ and $n=mp+r$.

\subsection{The common sequence of star operations}
\label{subsec:star-definition}

For adjacent affine simple reflections $s=s_i$ and $t=s_{i+1}$,
let $\mathcal D_R(s,t)=\{w:|R(w)\cap\{s,t\}|=1\}$. In each right
coset of $\langle s,t\rangle$, the elements of $\mathcal D_R(s,t)$
form two strings of length two. The right-star involution exchanges
the two members of each string. If $x,y\in\mathcal D_R(s,t)$, then
\begin{equation}\label{eq:green-right-star}
 \mu(x,y)=\mu(x^*,y^*)
 \qquad\text{\cite[Proposition~3.1(iii)]{Green}}.
\end{equation}
The two elements need not belong to the same string or coset.

In window coordinates, for three consecutive entries $(X,Y,Z)$ of a
periodic affine permutation, assume
\begin{equation}\label{eq:star-triple}
 Y<Z<X.
\end{equation}
Right multiplication by the reflection interchanging the first two
positions replaces $(X,Y,Z)$ with $(Y,X,Z)$.  The rank-two right descent set changes from $\{s\}$ to $\{t\}$,
and the length decreases by one. This local criterion will be used
throughout the proof.

\begin{theorem}
\label{thm:uniform-stars}
There exists a word $\sigma$ in affine simple reflections, depending
only on $(n,p)$, such that:
\begin{enumerate}
\item $g\sigma=u$, and every step along this word is a decreasing
right star;
\item for every regular inverse label $c$, the \emph{same}
right multiplications are decreasing right stars on $c$;
\item if $w=c\sigma=cg^{-1}u$, then
\begin{equation}\label{eq:star-endpoint-descents}
 R(w)=I,\qquad I\subseteq L(w),
\end{equation}
and, with the Hecke normalization of
Section~\ref{subsec:inverse-spherical},
\begin{equation}\label{eq:star-trace-transfer}
 \mu(g,c)=[h^{a_0+1}]\Tr(C_{cg^{-1}u}).
\end{equation}
\end{enumerate}
The inverse assignment is $c=wug$. In particular, the map
$c\mapsto cg^{-1}u$ is injective on the regular label set.
\end{theorem}

All spacing estimates below concern the fundamental window, not intervals across its boundary.

\subsection{Sorting the vacuum by height}
\label{subsec:vacuum-sweeps}

Tag the initial periodic entry $g(i)+kn$ at position $i+kn$ by
$(i,k)$, with $0\le i<n$ and $k\in\mathbb Z$.  Its height is
\begin{equation}\label{eq:star-tag-height}
 \operatorname{ht}(i,k)=i+pk.
\end{equation}
Tags move with their entries. Within a fibre of $H$, the numerical
values increase with the source index $i$, while their initial
positions decrease with $i$ (Lemma~\ref{lem:height-fibres}). Thus the
entries of a fixed height remain in decreasing order of value along
the integer line whenever only unequal heights are exchanged.

For a current periodic window, let $b_i$ be the height of its entry at
position $i$ minus the height at position $i-1$.  We use
$b_{i+n}=b_i$, with the height of a translated entry increased by $p$.
At the start,
\begin{equation}\label{eq:star-initial-differences}
 (b_0,b_1,\ldots,b_{n-1})=(p-n+1,1,\ldots,1).
\end{equation}
A right multiplication at $s_i$ interchanges the two heights at
positions $i-1,i$.  Hence its local effect on the difference vector is
\begin{equation}\label{eq:star-difference-update}
 (b_{i-1},b_i,b_{i+1})\longmapsto
 (b_{i-1}+b_i,-b_i,b_i+b_{i+1}).
\end{equation}

\begin{lemma}\label{lem:vacuum-sweep}
Starting from \eqref{eq:star-initial-differences}, whenever the unique
negative entry $b_s=-D$ is followed cyclically by $D$ ones, apply
\begin{equation}\label{eq:star-sweep-word}
 s_s,s_{s+1},\ldots,s_{s+D-1}
\end{equation}
on the right, in the displayed order. This procedure is well defined,
terminates, and ends at $u$. Each step is a decreasing right star
exchanging two unequal heights.
\end{lemma}
\begin{proof}
Initially $D=n-p-1\le n-3$, since $p\ge2$; if $D=0$ there is no
sweep.  During a sweep, just before its $j$-th step ($0\le j<D$),
the three consecutive affected entries $(X,Y,Z)$ have heights
\[
 t+D-j,\qquad t,\qquad t+1
\]
for some integer $t$.  Therefore $Y<X$ and $Y<Z$.  If $D-j>1$
then $Z<X$ follows from height monotonicity in the numerical value.
If $D-j=1$, the first and third entries have the same height,
but their relative order remains the original decreasing order
within that fibre of $H$, giving $Z<X$ again.  Thus
$Y<Z<X$ in every case, proving the right-star assertion and the
strict length decrease.

Successive applications of \eqref{eq:star-difference-update} have the
following effect on the cyclic difference vector:
\[
 (b_{s-1},-D,\underbrace{1,\ldots,1}_{D})
 \longmapsto
 (b_{s-1}-D,\underbrace{1,\ldots,1}_{D},0).
\]
The untouched entries belong to $\{0,1\}$. If $b_{s-1}-D<0$, it is
the unique negative entry, and its magnitude is at most $D$, so the
next sweep can start there. Since $D\leq n-3$ initially and never
increases, the displayed cyclic positions are distinct. This proves
that the procedure is well defined by induction.

Each individual step decreases Coxeter length by one.  Therefore
an infinite sequence is impossible.  At termination the heights are
nondecreasing along the entire integer line.  Entries of different
heights then create no affine inversions, because $H$ is
nondecreasing in the numerical value.  The order of entries having
one height has never changed, and remains decreasing.  Counting
those inversions in one affine period gives precisely
$\sum_t\binom{\ell_t}{2}=a_0$.

No exchange in the construction reverses two consecutive numerical
values: the strictly intermediate third entry in
\eqref{eq:star-triple} rules this out.  Hence the left descent set
is unchanged, and it still contains $I=L(g)$.  By parabolic
decomposition, an element having every left $I$-descent has Coxeter
length at least $\ell(u)$, with equality only for $u$.  Our terminal
element has length $a_0=\ell(u)$, and is therefore $u$.
\end{proof}

Write $\sigma$ for the concatenation of the sweeps.  In particular,
\begin{equation}\label{eq:star-sigma-identity}
 g\sigma=u,\qquad \sigma=g^{-1}u.
\end{equation}

\subsection{Window spacing and prefix estimates}
\label{subsec:star-spacing}

To transport the sweep between affine periods we combine the following upper bounds with \eqref{eq:regular-p-gap}.

\begin{lemma}\label{lem:star-prefix-strip}
Suppose $d\in\widetilde S_n$ has a strictly increasing fundamental
window and
\begin{equation}\label{eq:star-d-p-step}
 d(i+p)-d(i)<n\qquad(0\le i<n-p).
\end{equation}
If $0\le i<j<n$ and $a=\lfloor(j-i)/p\rfloor$, then
\begin{equation}\label{eq:star-prefix-strip-bound}
 0<d(j)-d(i)\le(a+1)n-2.
\end{equation}
\end{lemma}
\begin{proof}
Write $j-i=ap+v$, $0\le v<p$. The $a$ full $p$-steps contribute at most $a(n-1)$. If $v=0$, then $a\ge1$ and this is at most $(a+1)n-2$. Otherwise $[i+ap,j]$ is a proper subinterval of $[t,t+p]$, $t=\max\{0,j-p\}$, inside the fundamental window. Its increase is at most $n-2$, since the complementary part has positive integral increase. Hence $d(j)-d(i)\le a(n-1)+n-2\le(a+1)n-2$.
\end{proof}

\begin{lemma}\label{lem:star-vacuum-upper}
For the vacuum permutation~\eqref{eq:balanced-vacuum},
\begin{equation}\label{eq:star-vacuum-upper-bound}
 0<g(j)-g(i)<(a+1)n,
 \quad a=\left\lfloor\frac{j-i}{p}\right\rfloor,
 \quad0\le i<j<n.
\end{equation}
\end{lemma}
\begin{proof}
Write $i=Ap+s$, $j=Bp+t$, $0\le s,t<p$. By \eqref{eq:balanced-vacuum},
\begin{equation}\label{eq:star-vacuum-gap-formula}
 g(j)-g(i)=(B-A)(n+1)+B_t-B_s.
\end{equation}
Positivity follows from Lemma~\ref{lem:balanced-normalization}. For $t\ge s$ we have $B-A=a$ and must show $a+B_t-B_s<n$. Each block has length at least $m$, so $B_t-B_s\le n-m$, which suffices for $a<m$. If $a=m$, then $A=0$, $B=m$ and $t<r$, so $B_t-B_s<n-m$. For $t<s$, we have $B-A=a+1$ and need $B_s-B_t>a+1$. The bound $B_s-B_t\ge m$ suffices unless $a+1=m$; then $A=0$, $B=m$, $t<r$, and the long block at $t$ gives $B_s-B_t\ge m+1$.
\end{proof}

\subsection{Compatibility with all regular labels}
\label{subsec:simultaneous-stars}

\begin{lemma}\label{lem:all-label-stars}
At every prefix of $\sigma$, the right-star triple
$Y<Z<X$ occurring in the vacuum also satisfies $Y'<Z'<X'$
when the original source tags are assigned the values of any
regular inverse window $c$.  Thus every step of $\sigma$ is a
decreasing right star for $c$.
\end{lemma}
\begin{proof}
Fix a prefix $\sigma'$ of length $N$ and set $d=(\sigma')^{-1}$. Since $\ell(g\sigma')=\ell(g)-N$, the triangle inequality gives $\ell(\sigma')=N$ and every reduced expression for $\sigma'$ decreases length at every step from $g$. As $R(g)\cap J=\varnothing$, none begins in $J$; hence $d$ has increasing fundamental window. The consecutive values $g(i)$ and $g(i+p)-n=g(i)+1$ are never exchanged by the sweeps. Their initial positions satisfy $i+p-n<i$, so $d(i+p)-n<d(i)$ for $i+p<n$. Lemma~\ref{lem:star-prefix-strip} gives
\begin{equation}\label{eq:star-prefix-diff}
 0<d(j)-d(i)\le (a+1)n-2,\qquad a=\left\lfloor\frac{j-i}{p}\right\rfloor,\quad 0\le i<j<n.
\end{equation}
Tags $(i,k),(j,l)$, $i<j$, occupy positions $d(i)+kn,d(j)+ln$. If adjacent, $d(j)-d(i)=(k-l)n\pm1$; if two apart with $i$ earlier, the difference is $(k-l)n+2$. In both cases \eqref{eq:star-prefix-diff} implies $k-l\le a$. Summing the $p$-step inequalities of Lemma~\ref{lem:label-separation} and using strict increase gives, for every regular $c$,
\begin{equation}\label{eq:star-label-strip}
 c(j)-c(i)>an\qquad(0\le i<j<n).
\end{equation}
Thus $c(j)+ln>c(i)+kn$ in both configurations, including for $c=g$. Tags of the same source index differ in position by a nonzero multiple of $n\ge4$, so cannot occur within distance two.

For the vacuum triple $(X,Y,Z)$ with $Y<Z<X$, the adjacent comparisons imply $i_Y<i_Z$ and $i_Y<i_X$. If $i_X<i_Z$, the directed distance-two comparison would give $X<Z$. Therefore
\begin{equation}\label{eq:star-source-order}
 i_Y<i_Z<i_X.
\end{equation}
To transfer $Z<X$, set $a=\lfloor(i_X-i_Z)/p\rfloor$. The inequality $g(i_X)-g(i_Z)>(k_Z-k_X)n$ and Lemma~\ref{lem:star-vacuum-upper} imply $k_Z-k_X\le a$. Now \eqref{eq:star-label-strip} gives $c(i_X)+k_Xn>c(i_Z)+k_Zn$, so $Y'<Z'<X'$. Only the indicated directed distance-two comparison is used.
\end{proof}

\subsection{From right stars to the canonical trace}
\label{subsec:star-to-trace}
\begin{proof}[Proof of Theorem~\ref{thm:uniform-stars}]
Lemmas~\ref{lem:vacuum-sweep} and \ref{lem:all-label-stars} allow successive application of \eqref{eq:green-right-star}, giving
\begin{equation}\label{eq:star-mu-invariance}
 \mu(g,c)=\mu(g\sigma,c\sigma)=\mu(u,w),
 \qquad w=c\sigma.
\end{equation}
The adjacent comparisons in Lemma~\ref{lem:all-label-stars} give $R(w)=R(u)=I$. Right stars preserve left descents (no consecutive numerical values cross), so $I\subseteq L(c)=L(w)$. The length-additive left parabolic factorization $w=uv$ implies $u\le w$.
If $c=g$, then $w=u$ and both coefficients in
\eqref{eq:star-trace-transfer} vanish, since $\mu(g,g)=0$ and
$\Tr(C_u)=h^{a_0}$. Otherwise $w\ne u$. The usual left-descent
identity for ordinary Kazhdan--Lusztig polynomials gives
\begin{equation}\label{eq:star-left-descent-kl}
 P_{e,w}(z)=P_{u,w}(z).
\end{equation}
For the canonical basis coefficients in our normalization,
\[
 h_{x,w}(h)=h^{\ell(w)-\ell(x)}P_{x,w}(h^{-2}),
\]
so~\eqref{eq:star-left-descent-kl} implies
\begin{equation}\label{eq:star-coefficient-shift}
 h_{e,w}(h)=h^{a_0}h_{u,w}(h).
\end{equation}
Using~\eqref{eq:star-mu-invariance} and the definition
$\Tr(T_x)=\delta_{x,e}$ of the canonical symmetrizing trace gives
\[
 \mu(g,c)=[h]h_{u,w}
          =[h^{a_0+1}]h_{e,w}
          =[h^{a_0+1}]\Tr(C_w).
\]
Finally $g\sigma=u$ and $u^2=e$ imply
$\sigma=g^{-1}u$ and $\sigma^{-1}=ug$, proving the endpoint and
inverse-assignment formulas.
\end{proof}

\begin{example}\label{ex:star-sl6}
For $(n,p)=(6,4)$, the initial difference vector is
$(-1,1,1,1,1,1)$, and the sweep consists of $s_0$ alone. With the
windows of Example~\ref{ex:regular-sl6}, this gives
\[
\begin{array}{c|c}
\text{Initial window}&\text{After right multiplication by }s_0\\\hline
[-2,0,2,3,5,7]&[1,0,2,3,5,4]\\
{[-3,-2,0,5,7,8]}&[2,-2,0,5,7,3]\\
{[-6,1,2,3,4,11]}&[5,1,2,3,4,0]
\end{array}
\]
The first endpoint is $u=w_{\{s_1,s_5\}}$; all three endpoints have
right descent set $I=\{s_1,s_5\}$ contained in their left descent sets.
Here $a_0=2$. By Theorem~\ref{thm:s8-unique-exceptional-chain}, both nonvacuum endpoints are distinguished involutions with coefficient one, giving degrees $3q,6q$ as in Corollary~\ref{cor:counter}.
\end{example}

\section{Two-sided cells and the Plancherel formula}\label{sec:plancherel}

We compute the trace coefficient from Theorem~\ref{thm:uniform-stars} using the two lowest compatible $a$-values.

Retain $n=mp+r$, $2\le p<n$, $0\le r<p$, $I=L(g)$ and $u=w_I$.
In particular,
\begin{equation}\label{eq:s5-a0}
 a_0=\ell(u)=r\binom{m+1}{2}+(p-r)\binom m2.
\end{equation}
For a regular inverse label $c$, set $w(c)=cg^{-1}u$. Then
\begin{equation}\label{eq:s5-trace-target}
 \mu(g,c)=[h^{a_0+1}]\Tr(C_{w(c)}),\qquad
 R(w(c))=I\subseteq L(w(c)).
\end{equation}
All cell partitions are partitions of $n$. We first compute the trace
on the larger domain $I\subseteq L(w)\cap R(w)$, before imposing
regularity of the inverse label.

\subsection{The first two \texorpdfstring{$a$}{a}-values}
\label{subsec:s5-gap}

For a partition $\lambda\vdash n$, let $\lambda'$ be its conjugate,
and set
\begin{equation}\label{eq:s5-a-function}
 a(\lambda)=\sum_{j\ge1}\binom{\lambda'_j}{2}.
\end{equation}
The two-sided cells of the affine symmetric group are parametrized by
partitions, and $a(\lambda)$ is Lusztig's $a$-value on the cell
$\Delta_\lambda$ \cite{CLGLP,CPY}.
Write $(p^m,0)=(p^m)$ and define
\begin{equation}\label{eq:s5-three-partitions}
 \begin{aligned}
 \lambda_0&=(p^m,r),\\
 \lambda_+&=(p^m,r-1,1) &&\text{if }r\ge2,\\
 \lambda_-&=(p^{m-1},p-1,r+1) &&\text{if }r\le p-2.
 \end{aligned}
\end{equation}
The partitions $\lambda_+$ and $\lambda_-$ are omitted when their
respective existence conditions fail.

\begin{lemma}\label{lem:s5-row-bound}
If $I\subseteq L(w)\cap R(w)$ and $w\in\Delta_\lambda$, then
$\lambda_1\le p$.
\end{lemma}
\begin{proof}
The parabolic $W_I$ is a product of $p$ chains, with sizes
$\ell_t=m+\mathbf1_{\{t<r\}}$. By the descent rule for affine
RSK tabloids \cite{CLP}, the labels in each chain occupy strictly
increasing row numbers in a tabloid whose $\tau$-invariant contains
$I$. Each row can therefore meet each chain at most once. Applied
to either of the two tabloids of $w$, this bounds the row length by $p$.
\end{proof}

\begin{lemma}\label{lem:s5-complete-band}
Suppose $\lambda\vdash n$ and $\lambda_1\le p$.  Then
\begin{equation}\label{eq:s5-a-gap}
 a(\lambda)\ge a_0.
\end{equation}
Equality holds if and only if $\lambda=\lambda_0$.  Moreover,
\begin{equation}\label{eq:s5-adjacent-band}
 a(\lambda)=a_0+1
 \quad\Longleftrightarrow\quad
 \lambda\in\{\lambda_+,\lambda_-\},
\end{equation}
where nonexistent partitions are omitted.  Every other partition
with $\lambda_1\le p$ has $a(\lambda)\ge a_0+2$.
\end{lemma}
\begin{proof}
Pad the column lengths to $b_1\ge\cdots\ge b_p\ge0$ and put $d_i=b_i-m$, so $\sum_i d_i=r$. Expanding yields
\begin{equation}\label{eq:s5-a-gap-identity}
 a(\lambda)-a_0=\sum_{i=1}^p\binom{d_i}{2}.
\end{equation}
For integral $d$, $\binom d2\ge0$, with equality exactly at $0,1$ and value one exactly at $-1,2$. Thus sum zero gives $\lambda'_0=((m+1)^r,m^{p-r})$. Sum one gives a unique $2$ with $r-2$ ones, or a unique $-1$ with $r+1$ ones; sorting and conjugating gives respectively $\lambda_+$ ($r\ge2$) and $\lambda_-$ ($r\le p-2$). Here $m\ge1$ ensures nonnegative column lengths.
\end{proof}

\begin{proposition}\label{prop:s5-three-cell}
If $I\subseteq L(w)\cap R(w)$ and
$[h^{a_0+1}]\Tr(C_w)\ne0$, then
\begin{equation}\label{eq:s5-cell-support}
 w\in\Delta_{\lambda_0}\cup\Delta_{\lambda_+}
           \cup\Delta_{\lambda_-},
\end{equation}
with nonexistent cells omitted.
\end{proposition}
\begin{proof}
By Lemma~\ref{lem:s5-row-bound}, $\lambda_1\le p$. In our normalization $\Tr(C_w)=h^{\ell(w)}P^{\mathrm{KL}}_{e,w}(h^{-2})$. Lusztig's $\mathrm{P1}$ gives $2\deg P^{\mathrm{KL}}_{e,w}\le\ell(w)-a(w)$ in equal-parameter affine type A \cite{Lusztig}, hence $\operatorname{ord}_h\Tr(C_w)\ge a(w)$. Lemma~\ref{lem:s5-complete-band} excludes every other cell.
\end{proof}

\subsection{Parabolic cells and their tabloids}
\label{subsec:s5-tabloids}

\begin{lemma}\label{lem:s5-tabloid-count}
The number of tabloids of shape $\lambda$ whose $\tau$-invariant
contains $I$ equals
\begin{equation}\label{eq:s5-tabloid-numbers}
 \begin{array}{c|c}
 \lambda&\#\{T:\tau(T)\supseteq I\}\\\hline
 \lambda_0&1\\
 \lambda_+&r\quad(r\ge2)\\
 \lambda_-&p-r\quad(r\le p-2).
 \end{array}
\end{equation}
In particular, in the main two-sided cell there is a unique left
cell and a unique right cell with the prescribed $I$-descents; they
are the cells containing $u$.
\end{lemma}
\begin{proof}
Each full row of length $p$ contains one entry from every chain.
Moreover, the increasing row numbers along each chain determine
which of its entries occurs in a given occupied row. Thus it suffices
to specify the rows met by each chain.

For $\lambda_0$, the first $m$ rows are full, leaving the $r$ longer
chains to occupy the last row (absent if $r=0$). For $\lambda_+$,
the first $m$ rows are again full, and exactly one of the $r$ longer
chains occupies the final singleton row. For $\lambda_-$, after
$m-1$ full rows each longer chain meets both remaining rows, and
each shorter chain meets exactly one. The last row has room for
exactly one shorter chain. The three counts follow.

The affine tabloid parametrization of one-sided cells \cite{CPY,CLP}
now gives the assertion about left and right cells, since the longest
parabolic element $u$ lies in $\Delta_{\lambda_0}$ and has both
descent sets equal to $I$.
\end{proof}

\subsection{Isolation of the Plancherel summand}
\label{subsec:s5-plancherel-decomposition}

Use $h=\mathsf q^{-1}$ and $\mathsf v=-h$ in \cite{CLGLP}. Their extended Hecke algebra of $P\rtimes S_n$ contains our algebra for $W=Q\rtimes S_n$ as the identity component of the $P/Q$-grading. Bruhat intervals and bar involution restrict, so standard and KL bases agree and both traces extract the coefficient of $T_e$. The extended Plancherel identity thus applies unchanged to $C_w$ for $w\in W$. Cells restrict to the sum-zero affine Weyl group, with central period shift removed in the extended type-$A$ group; diagram rotations preserve affine RSK shape \cite[Appendix~A and Proposition~5.5]{KP}. For $\lambda\vdash n$, let $z_1,\ldots,z_{s}$
be the spectral variables indexed by the rows of $\lambda$, with
the central torus relation $\prod_{i=1}^{s}z_i^{\lambda_i}=1$.
Let $G_\lambda$ permute the variables corresponding to equal row
lengths.  Following \cite[Section~5.3]{CLGLP}, put
\begin{equation}\label{eq:s5-c-function}
 c^\lambda(z)=\prod_{1\le i<j\le s}\prod_{k=1}^{\lambda_j}
 \frac{1-(-h)^{\lambda_i-\lambda_j+2k}z_i^{-1}z_j}
      {1-(-h)^{-\lambda_i-\lambda_j+2k}z_i^{-1}z_j},
\end{equation}
\begin{equation}\label{eq:s5-density}
 D_\lambda(h,z)=\frac{C_\lambda(h^{-1})}
 {c^\lambda(z)c^\lambda(z^{-1})},\qquad
 \mathcal P_\lambda(w)=\frac{1}{|G_\lambda|}
 \CT_\lambda\!\left(D_\lambda(h,z)\chi_\lambda(C_w)\right).
\end{equation}
Here $C_\lambda$ is the normalizing scalar, $\chi_\lambda$ the representation trace, and $\CT_\lambda$ the prescribed formal spectral expansion of \cite[Section~5.3]{CLGLP}. The character lattice is $\mathbb Z^s/\mathbb Z\lambda$, so $\CT_\lambda(z^\beta)=1$ for $\beta\in\mathbb Z\lambda$ and zero otherwise (not the independent-variable constant term). The relative character pairing uses this same lattice and Weyl density \cite[Lemma~2.26]{CLGLP}. The Plancherel identity \cite[Theorem~5.4]{CLGLP} is
\begin{equation}\label{eq:s5-plancherel}
 \Tr(C_w)=\sum_{\lambda\vdash n}\mathcal P_\lambda(w).
\end{equation}

\begin{lemma}\label{lem:s5-off-cell}
Let $w\in\Delta_\mu$.  Then
\begin{equation}\label{eq:s5-off-cell}
 \begin{aligned}
 \mathcal P_\lambda(w)&=0&&\text{if }\mu\not\succeq\lambda,\\
 \operatorname{ord}_h\mathcal P_\lambda(w)&\ge a(\lambda)
    &&\text{if }\mu=\lambda,\\
 \operatorname{ord}_h\mathcal P_\lambda(w)&\ge a(\lambda)+1
    &&\text{if }\mu\succeq\lambda\text{ and }\mu\ne\lambda.
 \end{aligned}
\end{equation}
Here $\succeq$ denotes partition dominance.
\end{lemma}
\begin{proof}
The killing theorem \cite[Theorem~4.3]{CLGLP} gives the first
statement.  Boundedness and leading-matrix recognition
\cite[Theorems~4.7, 5.10 and Lemma~4.11]{CLGLP} give a matrix-entry
lower $h$-order $-a(\lambda)$, improved to
$-a(\lambda)+1$ outside $\Delta_\lambda$.
By \cite[Proposition~5.8]{CLGLP},
$D_\lambda\in h^{2a(\lambda)}R_\lambda[[h]]$, where $R_\lambda$
is the coefficient ring of the spectral expansion.
Matrix trace, finite sums and coefficientwise constant-term
extraction cannot introduce smaller powers of $h$.  Multiplying
these bounds proves~\eqref{eq:s5-off-cell}.
\end{proof}

\begin{proposition}
\label{prop:s5-spectral-isolation}
Suppose $I\subseteq L(w)\cap R(w)$ and $w$ is in one of the
three cells in~\eqref{eq:s5-cell-support}.  If $w\in\Delta_\mu$,
then
\begin{equation}\label{eq:s5-single-summand}
 [h^{a_0+1}]\Tr(C_w)
             =[h^{a_0+1}]\mathcal P_\mu(w).
\end{equation}
\end{proposition}
\begin{proof}
If $\mu=\lambda_0$, a nonzero summand must satisfy
$\lambda\preceq\lambda_0$, hence $\lambda_1\le p$. For
$\lambda\ne\lambda_0$, the first $a$-band lemma gives
$a(\lambda)\ge a_0+1$. The strict off-cell estimate therefore
excludes its contribution at order $a_0+1$.

If $\mu$ is adjacent, the main partition is not dominated by $\mu$.
When both adjacent partitions exist, they are incomparable: the
first $m$ row sums of $\lambda_+$ and $\lambda_-$ are $mp$ and
$mp-1$, while the first $m+1$ row sums are $n-1$ and $n$.
Thus both the main-cell summand and the other adjacent-cell summand
are killed. Every remaining dominated partition has
$a(\lambda)\ge a_0+2$, and its off-cell summand has order at least
$a_0+3$. In either case only $\mathcal P_\mu(w)$ contributes.
\end{proof}

\subsection{The next trace coefficient in the cell indexed by \texorpdfstring{$\lambda_0$}{lambda-0}}
\label{subsec:s5-main-jet}

Let
\begin{equation}\label{eq:s5-weyl-denominator}
 \Delta_\lambda(z)=\prod_{\alpha\in\Phi_{G_\lambda}}(1-z^\alpha).
\end{equation}
\begin{lemma}
\label{lem:s5-first-jet}
In the normalization above,
\begin{equation}\label{eq:s5-density-jet}
 h^{-2a(\lambda)}D_\lambda(h,z)
 =\Delta_\lambda(z)
   \bigl(1+hE_\lambda(z)+O(h^2)\bigr),
\end{equation}
where
\begin{equation}\label{eq:s5-E}
 E_\lambda(z)=
 \sum_{\substack{1\le i<j\le s\\\lambda_i-\lambda_j=1}}
 \left(z_i^{-1}z_j+z_i z_j^{-1}\right).
\end{equation}
\end{lemma}
\begin{proof}
In the rational $c$-function write $N=\sum_i\lambda_i$, $s=r(\lambda)$, $h=\mathsf q^{-1}$, $\mathsf v=-h$. Its scalar factor
\[
 C_\lambda(\mathsf q)=\mathsf q^{-N(N-1)}\prod_{i=1}^s
 \frac{\mathsf q^{\lambda_i(\lambda_i-1)}(1-\mathsf q^{-2})^{\lambda_i}}{1-\mathsf q^{-2\lambda_i}}
\]
is its leading monomial times $1+O(h^2)$. For $i<j$, $1\le k\le\lambda_j$, put $x=z_i^{-1}z_j$, $d=\lambda_i+\lambda_j-2k\ge0$, $e=\lambda_i-\lambda_j+2k\ge2$. The paired factors of $1/c^\lambda$ are
\[
 F_{ijk}(x)F_{ijk}(x^{-1}),\qquad F_{ijk}(x)=\frac{1-(-h)^{-d}x}{1-(-h)^e x}.
\]
If $d=0$ (equivalently $\lambda_i=\lambda_j=k$), the pair is $(1-x)(1-x^{-1})(1+O(h^2))$. Otherwise extracting $h^{-2d}$ leaves $1-(-h)^d(x+x^{-1})+O(h^{2d})+O(h^e)$. Hence the only linear correction is $h(x+x^{-1})$ when $d=1$, i.e. $k=\lambda_j$, $\lambda_i-\lambda_j=1$. The zero-$d$ factors give $\Delta_\lambda$. Since $\sum_{k=1}^{\lambda_j}d=\lambda_j(\lambda_i-1)$, the total leading exponent is
\[
 N(N-1)-\sum_i\lambda_i(\lambda_i-1)-2\sum_{i<j}\lambda_j(\lambda_i-1)=2a(\lambda).
\]
Collecting the linear corrections proves the assertion.
\end{proof}

\begin{proposition}
\label{prop:s5-main-coefficient}
Suppose $w\in\Delta_{\lambda_0}$ and
$I\subseteq L(w)\cap R(w)$.  Let $\rho_K$ be the affine diagram
rotation $(\rho_Kw)(i)=w(i+K)-K$, which identifies $I$ with the
standard parabolic of type $\lambda_0'$. There is a unique
$\gamma\in P^{(\lambda_0)}_+$ such that
$\rho_K(w)=\mathsf m_\gamma$, where $P^{(\lambda_0)}_+$ consists
of the weights in the fundamental $\lambda_0$-alcove that are
$\lambda_0$-dominant in the sense of \cite[equation~(2.7)]{CLGLP}.
If $r\ne p-1$, then
\begin{equation}\label{eq:s5-main-zero}
 [h^{a_0+1}]\Tr(C_w)=0.
\end{equation}
If $r=p-1$, write
\begin{equation}\label{eq:s5-Splusminus}
 S_+(z)=z_*^{-1}\sum_{i=1}^m z_i,\qquad
 S_-(z)=z_*\sum_{i=1}^m z_i^{-1},\qquad
 \left(\prod_{i=1}^m z_i^p\right)z_*^{p-1}=1.
\end{equation}
Then
\begin{equation}\label{eq:s5-main-characters}
 [h^{a_0+1}]\Tr(C_{\mathsf m_\gamma})
 =\langle\mathfrak s_\gamma,S_++S_-\rangle_{G_{\lambda_0}},
\end{equation}
where the pairing is the relative Weyl-character inner product.
In particular, only the two relative characters $S_+$ and $S_-$
can occur, each with coefficient one.
\end{proposition}
\begin{proof}
By Lemma~\ref{lem:s5-tabloid-count}, $w$ lies in the intersection of the left and right cells containing $u$. The rotation $\rho_K$ sends the fibre parabolic to the finite column parabolic of type $\lambda_0'$, preserving length, KL basis, trace and chain lengths (so Proposition~\ref{prop:s5-spectral-isolation} still applies). Write $w,u,I$ for the rotated data. Ordinary cell equivalence implies extended cell equivalence. The extended intersection is parametrized bijectively by $P^{(\lambda_0)}_+$ via $\gamma\mapsto\mathsf m_\gamma$ \cite[Theorem~7.4 and Remark~6.3]{CLGLP}; dominance is needed since $\mathsf m_{a\gamma}=\mathsf m_\gamma$ for $a\in G_{\lambda_0}$ \cite[Proposition~6.2]{CLGLP}.
The same theorem gives
\[
 \chi_{\lambda_0}(C_{\mathsf m_\gamma})
 =\mathfrak s_\gamma(z)h^{-a_0}
   \sum_{v\in W_I}h^{2\ell(v)}.
\]
Here the trace of the longest parabolic basis element is given by
\cite[Proposition~3.1 and the proof of Theorem~3.3]{CLGLP}:
$\chi_{\lambda_0}(C_u)=\mathsf q^{-a_0}\sum_{v\in W_I}
\mathsf q^{2\ell(v)}$. Replacing $\mathsf q$ by $h^{-1}$ and using
$\ell(uv)=a_0-\ell(v)$ yields the displayed expression.
The sum has constant term one and vanishing linear term.
Proposition~\ref{prop:s5-spectral-isolation} reduces the trace
coefficient to the Plancherel summand indexed by $\lambda_0$.  The leading
Plancherel density is $h^{2a_0}\Delta_{\lambda_0}$,
so Lemma~\ref{lem:s5-first-jet} and Weyl-character orthogonality
show that the target coefficient equals
$\langle\mathfrak s_\gamma,E_{\lambda_0}\rangle$. In this pairing the
second argument is evaluated at $z^{-1}$, which makes no difference
here because $E_{\lambda_0}(z^{-1})=E_{\lambda_0}(z)$.

If $r\ne p-1$, there are no row lengths differing by one, hence $E_{\lambda_0}=0$. Otherwise the $m$ pairs $(p,p-1)$ give $E_{\lambda_0}=S_++S_-$, the sum of two distinct dual irreducible relative characters. Orthogonality gives multiplicity one for each.
\end{proof}

\subsection{Distinguished involutions contributing to the trace}
\label{subsec:s5-adjacent}

In an adjacent cell, the coefficient of interest occurs at the
$a$-value itself, not one degree above it. Hence the leading-term
criterion replaces the first-order spectral calculation. Let
$\mathcal D$ denote Lusztig's set of distinguished involutions.
\begin{proposition}
\label{prop:s5-adjacent}
If $w\in\Delta_{\lambda_+}\cup\Delta_{\lambda_-}$ and
$I\subseteq L(w)\cap R(w)$, then
\begin{equation}\label{eq:s5-distinguished}
 [h^{a_0+1}]\Tr(C_w)=
 \begin{cases}1,&w\in\mathcal D,\\0,&w\notin\mathcal D.\end{cases}
\end{equation}
There are $r$ possible distinguished involutions in
$\Delta_{\lambda_+}$ when $r\ge2$, and $p-r$ in
$\Delta_{\lambda_-}$ when $r\le p-2$, before imposing the regular
inverse-label test.
\end{proposition}
\begin{proof}
Both adjacent cells have $a$-value $a_0+1$ by
Lemma~\ref{lem:s5-complete-band}.  Lusztig's distinguished-element
properties $\mathrm{P1}$, $\mathrm{P5}$ and $\mathrm{P13}$ in equal-parameter affine
type A identify the elements whose canonical trace has a nonzero
coefficient at $h^{a(w)}$; that coefficient is one
\cite{Lusztig}; see also \cite[Section~1.6]{CLGLP} for the
normalization of the leading coefficient in equal-parameter affine
type A. Each affine left cell has a unique distinguished
involution.  Since such an involution has identical left and right
descent sets, Lemma~\ref{lem:s5-tabloid-count} gives the displayed
numbers among the cells with the prescribed $I$-descents.
\end{proof}

\begin{theorem}
\label{thm:s5-first-trace}
Let $\mathcal F_{n,p}$ be the following finite set in the domain
$I\subseteq L(w)\cap R(w)$:
\begin{itemize}
\item the two relative-Satake elements with characters $S_+$ and
$S_-$ in $\Delta_{\lambda_0}$, present only when $r=p-1$;
\item the distinguished involutions in the adjacent cells
$\Delta_{\lambda_+}$ and $\Delta_{\lambda_-}$ satisfying
$I\subseteq L(w)\cap R(w)$, whenever these cells exist.
\end{itemize}
For every regular inverse label $c$,
\[
 \mu(g,c)=
 \begin{cases}
 1,&cg^{-1}u\in\mathcal F_{n,p},\\
 0,&cg^{-1}u\notin\mathcal F_{n,p}.
 \end{cases}
\]
Consequently the support is obtained by taking the elements of
$\mathcal F_{n,p}$ for which
\begin{equation}\label{eq:s5-inverse-filter}
 c=wug
\end{equation}
has a strictly increasing fundamental window and $I\subseteq L(c)$.
Before this test, the numbers of candidates are
\[
 \begin{array}{c|c|c}
 \text{Cell}&\text{Existence condition}&\text{Number}\\\hline
 \lambda_0&r=p-1&2\\
 \lambda_+&r\ge2&r\\
 \lambda_-&r\le p-2&p-r
 \end{array}
\]
\end{theorem}
\begin{proof}
The common sequence of right star operations and Proposition~\ref{prop:s5-three-cell}
exclude all other cells. Propositions~\ref{prop:s5-main-coefficient}
and~\ref{prop:s5-adjacent} identify the nonzero trace coefficients
within those cells and give their common value one. The map
$c\mapsto cg^{-1}u$ is injective, with inverse $w\mapsto wug$.
By Lemma~\ref{lem:labels}, the two conditions on the inverse window
are exactly regularity. Applying the uniform star theorem to any
inverse label satisfying them gives the converse. The candidate
counts for the adjacent cells follow from
Proposition~\ref{prop:s5-adjacent}.

For the cell indexed by $\lambda_0$, it remains to check that the
two characters in Proposition~\ref{prop:s5-main-coefficient} give
elements of the ordinary affine Weyl group, not just the extended
group. Suppose $r=p-1$. In the one-based row-reading tableau of
shape $(p^m,p-1)$, the dominant representatives of $S_+$ and $S_-$
are
\[
 \gamma_+=e_1-e_n,\qquad \gamma_-=e_{mp+1}-e_{mp},
\]
where $e_j$ denotes the standard weight coordinate. Indeed, the
row sums are $(1,0,\ldots,0;-1)$ and $(0,\ldots,0,-1;1)$,
respectively, with the last entry separated from the $m$ long-row
entries. The entries in each row are weakly decreasing and differ
by at most one; the row sums on the long rows are weakly decreasing.
Thus $\gamma_\pm\in P^{(\lambda_0)}_+$ by
\cite[Proposition~2.6 and equation~(2.7)]{CLGLP}.
Moreover, $\gamma_\pm\in Q$. In the construction of
$\mathsf m_{\gamma_\pm}$ in \cite[Definition~6.1 and equation~(2.4)]{CLGLP},
the pseudo-translation is $t_{\gamma_\pm}y_{\gamma_\pm}$ with
$y_{\gamma_\pm}\in S_n$, and all other factors lie in $S_n$.
Hence the entire defining double coset, including its longest
representative, lies in $W=Q\rtimes S_n$.
By the cell restriction described in
Section~\ref{subsec:s5-plancherel-decomposition}, both representatives
lie in the ordinary cell of shape $\lambda_0$ and have the prescribed
parabolic descents after applying $\rho_K^{-1}$.
They are distinct by the relative Satake parametrization, and each
has trace coefficient one. This proves the count of two in the
ordinary affine Weyl group. Their regular inverse labels are
identified in Section~\ref{sec:main-cell-windows}.
\end{proof}

\section{Distinguished involutions in adjacent cells}
\label{sec:distinguished-filter}\label{sec:cyclic-rsk}\label{sec:unique-chain}

The trace candidates of Section~5 need not have regular inverse preimages.
We impose regularity in the adjacent cells using cyclic cuts and finite
Robinson--Schensted insertion; Section~7 handles the main cell.

Retain the notation of Sections~\ref{sec:windows}--\ref{sec:plancherel},
in particular $n=mp+r$, $I=L(g)$, $u=w_I$, and $\ell_t,B_t,E_t,K$.
All affine windows and tableau rows are numbered from zero.

\subsection{Regularity in coordinates on the fibres}
\label{subsec:s6-fibre-ranks}
By Lemma~\ref{lem:height-fibres}, every $z\in\mathbb Z$ admits a
\emph{unique} representation
\begin{equation}\label{eq:s6-fibre-decomposition}
 z=na+B_t+b+K,
 \qquad a\in\mathbb Z,\quad 0\le t<p,\quad 0\le b<\ell_t.
\end{equation}
Its height is $H(z)=pa+t$. The integer $b$ is the zero-based
position of $z$ in its fibre.
For a normalized affine permutation $c$, write
\begin{equation}\label{eq:s6-coordinate-data}
 c(i)=na_i+B_{t_i}+b_i+K,\qquad
 h_i=pa_i+t_i,\qquad
 j_i=\#\{j<i:t_j=t_i\},\quad 0\le i<n.
\end{equation}
Thus $h_i=H(c(i))$.

\begin{lemma}\label{lem:s6-automatic-constraints}
For every $c\in\widetilde S_n$, regardless of any descent
condition, the coordinates~\eqref{eq:s6-coordinate-data} satisfy
\begin{equation}\label{eq:s6-automatic}
 \#\{i:t_i=t\}=\ell_t\quad(0\le t<p),
 \qquad\sum_{i=0}^{n-1}h_i=\frac{n(n-1)}2.
\end{equation}
Consequently $\nu_i=i-h_i$ defines an element
$\nu=(\nu_0,\ldots,\nu_{n-1})\in Q$, though it need not be
dominant.
\end{lemma}
\begin{proof}
The intervals $[B_t+K,E_t+K]$ partition a complete residue system
modulo $n$, proving the first identity. Write $c(i)=g(\pi(i))+nk_i$
with $\pi$ a permutation of $\{0,\ldots,n-1\}$. Normalization gives
$\sum_i k_i=0$, so $\sum_i h_i=\sum_i(\pi(i)+pk_i)=\sum_i i$.
Thus $\nu\in Q$.
\end{proof}

\begin{theorem}
\label{thm:s6-rank-certificate}
Let $c\in\widetilde S_n$ and extract $(a_i,t_i,b_i,h_i,j_i)$
from~\eqref{eq:s6-coordinate-data}.  The following conditions are
equivalent:
\begin{enumerate}
\item $c$ is a regular inverse label, i.e.
      $c(0)<\cdots<c(n-1)$ and $I\subseteq L(c)$;
\item $h_0<h_1<\cdots<h_{n-1}$ and $b_i=j_i$ for every $i$;
\item $\nu_i=i-h_i$ is dominant and
\begin{equation}\label{eq:s6-reconstruction-test}
 c(i)=na_i+B_{t_i}+j_i+K\quad(0\le i<n).
\end{equation}
\end{enumerate}
In this case $c=c_\nu$ in
Theorem~\ref{thm:regular-parameterization}, and the formula
recovers the finite highest weight $\nu$ directly.
\end{theorem}
\begin{proof}
Since $\nu_i-\nu_{i+1}=h_{i+1}-h_i-1$, (2) and (3) are equivalent.
Assume (1). By Lemma~\ref{lem:labels} the heights strictly increase.
For a fixed $t$, enumerate the indices with $t_i=t$ as
$i_0<\cdots<i_{\ell_t-1}$; then $a_{i_j}$ strictly increases.
The preimage of $na+B_t+b_{i_j}+K$ is
\begin{equation}\label{eq:s6-fibre-inverse-position}
 q_j=i_j+n(a-a_{i_j}).
\end{equation}
Thus $q_j$ strictly decreases, since $0<i_{j'}-i_j<n$ for $j<j'$.
The inclusion $I\subseteq L(c)$ forces preimages to decrease with
increasing fibre position. As the $b_{i_j}$ permute
$0,\ldots,\ell_t-1$, we obtain $b_{i_j}=j$.
Conversely, (2) gives a dominant $\nu\in Q$ with the required
residue multiplicities by Lemma~\ref{lem:s6-automatic-constraints}.
The reconstruction formula in Theorem~\ref{thm:regular-parameterization}
then identifies $c=c_\nu$ and proves regularity.
\end{proof}

Both conditions in the criterion are essential: for $s\in I$, the
window $sg$ has the same heights as $g$, but is not longest in its left
$W_I$-coset. It therefore fails the condition on positions within the fibres.

\subsection{Trace candidates and cyclic cuts}
\label{subsec:s6-candidate-inversion}\label{subsec:s7-chains}
Theorem~\ref{thm:s5-first-trace} identifies the support of the $\mu$-coefficients with the
regular inverse preimages of the finite set $\mathcal F_{n,p}$.
In the adjacent cells the candidates are distinguished involutions, and
hence their preimages necessarily satisfy
\begin{equation}\label{eq:s6-twisted-involution}
 c g^{-1}u c=ug.
\end{equation}
This identity is equivalent to $(cg^{-1}u)^2=e$, but does not by itself
imply that the resulting involution is distinguished.

The coordinate criterion reduces the support in
Theorem~\ref{thm:s5-first-trace} to a finite set. Before imposing
regularity there are
at most $2\mathbf1_{\{r=p-1\}}+r\mathbf1_{\{r\ge2\}}+(p-r)\mathbf1_{\{r\le p-2\}}\le p+1$
candidates; the resulting weights are $\nu_i=i-H(c(i))$ and their degrees
are given by Remark~\ref{rem:label-degree}. We next identify the regular labels in the adjacent cells.

View the nodes $0,1,\ldots,n-1$ as residues modulo $n$; an edge
$k-1\to k$ belongs to the oriented graph if and only if $s_k\in I$.
As $I$ is proper, its connected components can be written uniquely as
oriented cyclic intervals
\begin{equation}\label{eq:s7-chains}
 C_a=(c_{a,0},c_{a,1},\ldots,c_{a,\ell_a-1}),
 \qquad c_{a,b+1}\equiv c_{a,b}+1\pmod n,
\end{equation}
where $\ell_a\in\{m,m+1\}$, exactly $r$ chains have length
$m+1$, and exactly $p-r$ chains have length $m$.
Here the chains are indexed in their cyclic order, not necessarily
in the residue order of the fibres of $H$.
The chain index $a$ differs from the block index $t$
of Section~\ref{subsec:height-fibres}.

By Lemma~\ref{lem:s5-tabloid-count}, the adjacent-cell tabloids are
parametrized by the choice of a single chain whose final entry
is moved down one row. Their row assignments are as follows:
\begin{enumerate}
\item For $\lambda_+=(p^m,r-1,1)$, $r\ge2$, choose a chain
$C_e$ of length $m+1$.  Put $c_{a,b}$ into row $b$, except that
the final entry $c_{e,m}$ goes into row $m+1$ rather than row $m$.
Write this tabloid as $T_e^+$.
\item For $\lambda_-=(p^{m-1},p-1,r+1)$, $r\le p-2$, choose a
chain $C_e$ of length $m$.  Put $c_{a,b}$ into row $b$, except
that its final entry $c_{e,m-1}$ goes into row $m$ rather than
row $m-1$.  Write this tabloid as $T_e^-$.
\end{enumerate}
Rows are numbered starting at zero, from top to bottom.

\medskip
For a tabloid $T$ with entries in $\mathbb Z/n\mathbb Z$, and
$j\in\mathbb Z/n\mathbb Z$, write $T^{(j)}$ for the row sets
obtained by relabelling $x\mapsto x-j\pmod n$, with representatives
$0,\ldots,n-1$, and sorting each row increasingly.
The result is initially only a row-standard tableau; being standard
also requires strict increase down the columns.

\begin{lemma}
\label{lem:s7-cut}
Let $T=T_e^+$ or $T_e^-$ be one of the above adjacent-cell
tabloids, and let $j$ be the first entry of the chain immediately
following $C_e$ in cyclic order.  Then $T^{(j)}$ is a standard
Young tableau of the same shape as $T$.
\end{lemma}
\begin{proof}
Read the chains in cyclic order, with $C_e$ last. For each prefix let
$N_b$ count entries in row $b$. The sorted rows form a standard
tableau exactly when every prefix satisfies
\begin{equation}\label{eq:s7-ballot}
 N_0\ge N_1\ge N_2\ge\cdots,
\end{equation}
since the $k$-th entry in row $b+1$ must follow the $k$-th in row $b$.
Each ordinary chain contributes $0,1,\ldots,\ell_a-1$, preserving
these inequalities. The chosen chain follows the same pattern except
for its last entry. In the plus case, the $r-1\ge1$ other long chains
have already supplied row $m$, allowing the final entry in row $m+1$.
In the minus case the $p-r-1\ge1$ other short chains give
$N_{m-1}>N_m$ before the final entry in row $m$ (also when $m=1$).
All other inequalities follow from the ordinary chain sequences.
\end{proof}

\medskip
For a standard Young tableau $S$, let
$\operatorname{RSK}^{-1}(S,S)$ denote the ordinary inverse
Robinson--Schensted permutation with insertion and recording
tableaux both equal to $S$.  We use the zero-based convention
for $S_n$.  Let $v$ be periodically extended to the integers by
$v(i+n)=v(i)+n$.
Define the diagram rotation $\mathcal R_j$ on affine permutations by
\begin{equation}\label{eq:s7-rotation}
 (\mathcal R_jw)(i)=w(i+j)-j.
\end{equation}
It preserves the normalized affine Weyl subgroup.

\begin{theorem}
\label{thm:s7-finite-rsk}
For any adjacent-cell tabloid $T=T_e^\pm$, choose the cyclic cut
$j$ of Lemma~\ref{lem:s7-cut} and set
\begin{equation}\label{eq:s7-rsk-inverse}
 S=T^{(j)},\qquad v=\operatorname{RSK}^{-1}(S,S),\qquad
 \quad w_T(i)=v(i-j)+j.
\end{equation}
Then $w_T\in\widetilde S_n$ is the unique distinguished
involution in the affine left cell indexed by $T$.
In particular $w_T$ belongs to $\Delta_{\lambda_+}$ or
$\Delta_{\lambda_-}$, respectively, and
$ I\subseteq L(w_T)\cap R(w_T)$.
The resulting affine element is independent of any additional
cyclic cut for which the relabelled tabloid is standard.
\end{theorem}
\begin{proof}
By Lemma~\ref{lem:s7-cut}, $S$ is standard. RSK symmetry gives
$v^{-1}=v$, so $v$ is distinguished by \cite[Lemma~6.4]{KP}; so is
$w_T=\mathcal R_j^{-1}(v)$ by \cite[Lemma~6.3]{KP}.
The word of $M$ successive periods of $v$ is a direct sum of $M$
finite permutations, and its insertion rows concatenate those of $S$
translated by $0,n,\ldots,(M-1)n$. The row-multiset difference for
$M+1$ and $M$ periods, for sufficiently large $M$, therefore gives
$S$ as the affine insertion tabloid by
\cite[Theorem~7.3 and Corollary~7.5]{CPY}. Applying the same argument
to $v^{-1}=v$ gives the recording tabloid (\cite[Remark~7.7]{CPY}).
Rotation transports both tabloids to $T$ by \cite[Proposition~5.5]{KP}.
The $\tau$-invariant rule \cite[Proposition~3.6]{CLP} gives both descent
sets as $\tau(T)\supseteq I$. Uniqueness of the distinguished element
$(T,T,0)$ in the left cell follows from \cite[Theorem~6.1]{KP}, and
also proves independence of the admissible cut.
\end{proof}

\subsection{Two block insertion identities}\label{subsec:s8-rsk}
Two elementary row-insertion identities give explicit permutations
for the adjacent-cell candidates, uniformly in the rank.

For a consecutive integer block $C=[a,a+d-1]$ write
$\operatorname{rev}(C)$ for its reversal.  The \emph{direct sum} of
permutations on consecutively placed blocks acts separately by the
specified permutations on the blocks.  Under ordinary RSK, direct
sums correspond to rowwise concatenation of the two insertion
and recording tableaux (with the appropriate shifts of entries).
We use the usual row-insertion convention and zero-based row numbers.

\begin{lemma}\label{lem:s8-sandwich}
Let $L\ge1$, and $s\ge0$, with $s=0$ when $L=1$.  Take, in
increasing order, two blocks $A,B$ of length $L$ separated by $s$
blocks $M_1,\dots,M_s$ of length $L-1$.  Write
$A=[0,L-1]$, $B=[b,b+L-1]$, where $b=L+s(L-1)$.
Define a permutation $D_{L,s}$ by swapping $0$ with $b+L-1$,
reversing $A\setminus\{0\}$ and $B\setminus\{b+L-1\}$,
and reversing each $M_i$.  Then $D_{L,s}^2=e$, and
\begin{equation}\label{eq:s8-sandwich-rsk}
 \operatorname{RSK}(D_{L,s})=(T_{L,s},T_{L,s}),
\end{equation}
where $T_{L,s}$ has one entry from every block in each row
$0,\dots,L-2$, the last entry of $A$ in row $L-1$, and the
last entry of $B$ in row $L$.
\end{lemma}
\begin{proof}
See Appendix~\ref{app:sandwich}.
\end{proof}

\begin{lemma}\label{lem:s8-staircase}
Let $m\ge1$ and $s\ge0$.  Take a short block $C_0$ of length
$m$, then $s$ consecutive long blocks $C_1,\ldots,C_s$ of
length $m+1$, followed by a final short block $C_{s+1}$ of length
$m$.  On their union define $E_{m,s}$ as follows:
for each $0\le i\le s$, exchange the first element of $C_i$
with the last element of $C_{i+1}$; within each block reverse the
remaining, unpaired elements.  Then $E_{m,s}$ is an involution and
\begin{equation}\label{eq:s8-staircase-rsk}
 \operatorname{RSK}(E_{m,s})=(U_{m,s},U_{m,s}),
\end{equation}
where all blocks use row numbers in increasing order, except that
the last entry of $C_{s+1}$ occurs in row $m$ instead of row
$m-1$.  Equivalently, the row words of the consecutive blocks are
\[
 (0,\ldots,m-1),\quad
 \underbrace{(0,\ldots,m),\ldots,(0,\ldots,m)}_{s\ \text{long blocks}},
 \quad(0,\ldots,m-2,m).
\]
\end{lemma}
\begin{proof}
See Appendix~\ref{app:staircase}.
\end{proof}

\subsection{Block models and exclusion of nonregular candidates}
\label{subsec:s8-block-candidates}
For each height residue $0\le t<p$, write
\begin{equation}\label{eq:s8-fibre-interval}
 F_t^{(a)}=[na+B_t+K,\,na+B_t+K+\ell_t-1].
\end{equation}
By Lemma~\ref{lem:height-fibres}, $u$ reverses every such
interval.  Write $F_t=F_t^{(0)}$ and extend any permutation
constructed below periodically by $n$.

\begin{proposition}\label{prop:s8-explicit-blocks}
The adjacent distinguished involutions $w_t^\pm$ of
Theorem~\ref{thm:s7-finite-rsk}, indexed by the fibre $t$ corresponding to the chosen chain, are given by the following explicit
block operations, with $u$ retained on all unnamed fibres of $H$:
\begin{enumerate}
\item In the $\lambda_+$ cell, if $1\le t\le r-1$, replace the
reversal of the consecutive equal-length fibres $F_{t-1},F_t$
by $D_{m+1,0}$.
\item In the $\lambda_-$ cell, if $r+1\le t\le p-1$, replace the
reversal of $F_{t-1},F_t$ by $D_{m,0}$.
\item For the $\lambda_+$ candidate $t=0$, the modified fibres
are $F_{r-1}^{(-1)}$ and $F_0$, with the $p-r$ intermediate short
fibres between them.  Replace their individual reversals by the
involution $D_{m+1,p-r}$, leaving the intervening
short-fibre reversals unchanged.
\item For the $\lambda_-$ candidate $t=r$, use the chain of
fibres
\begin{equation}\label{eq:s8-survivor-minus-chain}
 F_{p-1}^{(-1)},F_0,F_1,\ldots,F_{r-1},F_r.
\end{equation}
Replace their independent reversals by $E_{m,r}$, leaving the
other fibres unchanged.  For $r=0$ this is the two-short-block
instance $E_{m,0}=D_{m,0}$ across the affine-period boundary.
\end{enumerate}
\end{proposition}
\begin{proof}
The chains follow the cyclic fibre order $F_0,\ldots,F_{p-1}$.
Cut immediately after the chosen chain as in Lemma~\ref{lem:s7-cut}.
In (1) and (2), the last two blocks have equal length and the row
assignments are those of Lemma~\ref{lem:s8-sandwich} with $s=0$.
In (3), the last blocks are $F_{r-1}^{(-1)}$, the $p-r$ short fibres,
and $F_0$, preceded by $r-2$ long blocks. Apply the same lemma with
$s=p-r$. In (4), the chain~\eqref{eq:s8-survivor-minus-chain} follows
$p-r-2$ short blocks and Lemma~\ref{lem:s8-staircase} applies.
The initial blocks in all four cases are independent reversals (possibly
none), so RSK direct sums give precisely the two tableaux of the cut.
Theorem~\ref{thm:s7-finite-rsk} identifies the rotated permutations.
\end{proof}

The regularity obstruction for all the nonboundary cases is the same:
two consecutive entries in the inverse window are reversed.

\begin{lemma}\label{lem:s8-strict-descent}
Let $t$ index a plus candidate with $1\le t\le r-1$,
or a minus candidate with $r+1\le t\le p-1$.
Then, for $c_t=w_t^\pm ug$, one has
\begin{equation}\label{eq:s8-bad-descent}
 c_t(t-1)=g(t-1)+1>g(t-1)=c_t(t).
\end{equation}
In particular $c_t$ is not a regular inverse label.
\end{lemma}
\begin{proof}
Put $L=\ell_{t-1}=\ell_t$ and $a=g(t-1)$, so $g(t)=a+L$.
Then $ug(t-1)=a+L-1$ and $ug(t)=a+2L-1$; the operation $D_{L,0}$
of Proposition~\ref{prop:s8-explicit-blocks} sends these to $a+1$
and $a$, respectively, including $L=1$. This proves
\eqref{eq:s8-bad-descent} within the fundamental window.
\end{proof}

\subsection{Weights with nonzero coefficients in the adjacent cells}
\label{subsec:s8-survivors}\label{subsec:s7-weights}
The preceding exclusion leaves only the indices $0$ and
$r$ in the plus and minus cells, respectively. We identify their
preimages by constructing the corresponding regular weights directly.

\begin{lemma}
\label{lem:s7-regular-weights}
\begin{enumerate}
\item If $r\ge2$, set $L=p-r+1$ and
\begin{equation}\label{eq:s7-nu-plus}
 \nu_+=L(1,0^{n-2},-1)=L\theta.
\end{equation}
Then $\nu_+$ satisfies the residue-multiplicity condition of
Theorem~\ref{thm:regular-parameterization}, and the associated
integral-level conformal degree is
\begin{equation}\label{eq:s7-degree-plus}
 d(\nu_+)=(m+1)(p-r+1).
\end{equation}
\item If $r\le p-2$, set $a=r+1$. Since
$n-2a=mp-r-2\ge p-r-2\ge0$, the weight
\begin{equation}\label{eq:s7-nu-minus}
 \nu_-=(1^a,0^{n-2a},(-1)^a).
\end{equation}
is well defined (the zero block is empty when $m=1$ and $r=p-2$).
It satisfies the same residue-multiplicity condition, and
\begin{equation}\label{eq:s7-degree-minus}
 d(\nu_-)=m(r+1).
\end{equation}
\end{enumerate}
At rational shifted level $p/q$ these degrees are multiplied by
$q$, by the denominator comparison in
Section~\ref{subsec:denominator}.
\end{lemma}
\begin{proof}
For $\nu_+$ the heights replace $0,n-1$ by $-L,(m+1)p$, whose
residues are $r-1,0$ instead of $0,r-1$. For $\nu_-$ they replace
$r,mp-1$ by $-1,n$, again exchanging the residues. Both weights
are dominant, so the heights increase strictly. The norm identities
$(\theta,\theta)=2$, $(\rho,\theta)=n-1$ and
$(\nu_-,\nu_-)=2a$, $(\rho,\nu_-)=a(n-a)$ give
\[
 d(\nu_+)=\frac{L(L+n-1)}p=(m+1)L,\qquad
 d(\nu_-)=\frac{a(n-a+1)}p=ma.
\]
Apply Theorem~\ref{thm:regular-parameterization} and
Remark~\ref{rem:label-degree} for the integral and rational labels.
\end{proof}

\begin{lemma}\label{lem:s8-fibre-to-label}
For every integer $a$, residue $t$ and index $b$ within the fibre,
\begin{equation}\label{eq:s8-ugi-formula}
 g^{-1}u(na+B_t+b+K)
 =p(\ell_t-1-b)+t+n(a-\ell_t+1+b).
\end{equation}
\end{lemma}
\begin{proof}
The element $u$ takes the $b$-th value of this fibre to the
$(\ell_t-1-b)$-th.  The inverse-image formula from
\eqref{eq:balanced-vacuum} then gives the displayed expression.
\end{proof}

\begin{proposition}\label{prop:s8-explicit-survivors}
The distinguished involutions indexed by $t=0$
(plus, if $r\ge2$) and $t=r$ (minus, if $r\le p-2$) have the
regular inverse preimages
\begin{equation}\label{eq:s8-survivor-preimages}
 w_0^+ug=c_{\nu_+},\quad
 \nu_+=(p-r+1)(1,0^{n-2},-1),
\end{equation}
\begin{equation}\label{eq:s8-survivor-preimages-minus}
 w_r^-ug=c_{\nu_-},\quad
 \nu_-=(1^{r+1},0^{n-2r-2},(-1)^{r+1}).
\end{equation}
\end{proposition}
\begin{proof}
Both weights are regular by Lemma~\ref{lem:s7-regular-weights}.
For $\nu_+$ put $L=p-r+1$. Its heights are
\[
 h_0=-L,\qquad h_{n-1}=(m+1)p,\qquad
 h_i=i\quad(1\le i\le n-2).
\]
Applying~\eqref{eq:label-construct} gives the following
complete list of changes to the vacuum window:
\begin{equation}\label{eq:s8-plus-window}
\begin{aligned}
 c_{\nu_+}(0)&=K+B_{r-1}-n,&\quad
 c_{\nu_+}(n-1)&=K+n(m+1)+m,\\
 c_{\nu_+}(ap)&=g(ap)-1 &(1\le a\le m),\\
 c_{\nu_+}(ap+r-1)&=g(ap+r-1)+1 &(0\le a<m),
\end{aligned}
\end{equation}
with every remaining entry equal to $g(i)$.
For an explicit comparison on the fibres, write
$X_t^{(a)}(b)=na+B_t+b+K$ and put
$w_\nu=c_\nu g^{-1}u$.  If $k=\ell_t-1-b$, then
\eqref{eq:s8-ugi-formula} gives
\begin{equation}\label{eq:s8-endpoint-fibre-action}
 w_\nu(X_t^{(a)}(b))=c_\nu(t+kp)+n(a-k).
\end{equation}
We use this identity at $a=0$; all other values follow by periodicity.
For the plus weight the changes in~\eqref{eq:s8-plus-window} give
\[
\begin{array}{c|c|l}
 t&b&w_{\nu_+}(X_t^{(0)}(b))\\\hline
 0&m&X_{r-1}^{(-1)}(0)\\
 0&0\le b<m&X_0^{(0)}(m-1-b)\\
 r-1&0&X_0^{(1)}(m)\\
 r-1&1\le b\le m&X_{r-1}^{(0)}(m+1-b).
\end{array}
\]
On every other fibre $w_{\nu_+}=u$. These formulas exchange the
first value of $F_{r-1}^{(-1)}$ with the last value of $F_0$, and
reverse the unpaired entries. They identify precisely the involution after cyclic relabelling in Proposition~\ref{prop:s8-explicit-blocks}(3), so
$c_{\nu_+}g^{-1}u=w_0^+$.

For $\nu_-$ put $a=r+1$. Its heights are
\begin{equation}\label{eq:s8-minus-heights}
 h_i=\begin{cases}
 i-1&0\le i\le r,\\
 i+1&mp-1\le i\le mp+r-1,\\
 i&\text{otherwise}.
 \end{cases}
\end{equation}
The ranges are disjoint since $r\le p-2$. For $r\ge1$, in each
long fibre $t<r$ the levels $0,m$ come from $i=t+1,mp+t-1$,
respectively; intermediate ranks are unchanged. In residue $p-1$
insert $-1$ at rank zero, shifting retained ranks $k$ to $k+1$;
in residue $r$ delete the first height $r$, shifting $k$ to $k-1$.
Other short fibres retain their ranks. Substitution in
\eqref{eq:s8-endpoint-fibre-action} gives
\[
\begin{array}{c|c|l}
 t&b&w_{\nu_-}(X_t^{(0)}(b))\\\hline
 0&m&X_{p-1}^{(-1)}(0)\\
 1\le t<r&m&X_{t-1}^{(0)}(0)\\
 0\le t<r&1\le b<m&X_t^{(0)}(m-b)\\
 0\le t<r-1&0&X_{t+1}^{(0)}(m)\\
 r-1&0&X_r^{(0)}(m-1)\\
 p-1&0&X_0^{(1)}(m)\\
 p-1&1\le b\le m-1&X_{p-1}^{(0)}(m-b)\\
 r&m-1&X_{r-1}^{(0)}(0)\\
 r&0\le b<m-1&X_r^{(0)}(m-2-b).
\end{array}
\]
All unnamed fibres are reversed. Empty ranges, including the
interiors of long fibres when $m=1$, make no contribution.
When $r=0$, the two changed heights are $-1$ and $n=mp$;
residue $p-1$ gains a first height and loses its last, and residue
zero loses its first height and gains a last. The same substitution
now gives
\[
\begin{array}{c|c|l}
 t&b&w_{\nu_-}(X_t^{(0)}(b))\\\hline
 0&m-1&X_{p-1}^{(-1)}(0)\\
 0&0\le b<m-1&X_0^{(0)}(m-2-b)\\
 p-1&0&X_0^{(1)}(m-1)\\
 p-1&1\le b\le m-1&X_{p-1}^{(0)}(m-b).
\end{array}
\]
Again all other fibres are reversed. In both cases the displayed
maps are precisely the endpoint transpositions and internal reversals
of $E_{m,r}$ on the chain~\eqref{eq:s8-survivor-minus-chain}.
Consequently $c_{\nu_-}g^{-1}u=w_r^-$.  Right multiplication
by $ug$ gives both desired identities.
\end{proof}

\begin{theorem}\label{thm:s8-unique-exceptional-chain}
For every $n\ge4$ and $2\le p<n$, the adjacent-cell regular
inverse-preimage classification is uniform:
\begin{enumerate}
\item If $r\ge2$, the $r$ distinguished involutions in
$\Delta_{\lambda_+}$ with both $I$-descent inclusions have
exactly one regular inverse preimage.  It is $c_{\nu_+}$,
corresponding to the fibre indexed by $t=0$.
\item If $r\le p-2$, the $p-r$ distinguished involutions in
$\Delta_{\lambda_-}$ with both $I$-descent inclusions have
exactly one regular inverse preimage.  It is $c_{\nu_-}$,
corresponding to the fibre indexed by $t=r$.
\end{enumerate}
Consequently, under the cellwise canonical-trace identification
of Section~\ref{sec:plancherel}, these and only these regular
labels contribute through the two adjacent cells, and their
Kazhdan--Lusztig $\mu$-coefficients equal $1$.
At shifted level $p/q$ the associated finite weights and
candidate conformal degrees are
\begin{equation}\label{eq:s8-final-adjacent-data}
 \begin{array}{c|c|c}
 \text{cell}&\text{finite highest weight}&\text{degree}\\\hline
 \lambda_+&(p-r+1)\theta&(m+1)(p-r+1)q\\
 \lambda_-&(1^{r+1},0^{n-2r-2},(-1)^{r+1})&m(r+1)q.
 \end{array}
\end{equation}
The degree assertion uses the denominator comparison from
Section~\ref{subsec:denominator}.
\end{theorem}
\begin{proof}
Proposition~\ref{prop:s8-explicit-blocks} lists all candidates;
Lemma~\ref{lem:s8-strict-descent} excludes the nonboundary indices,
and Proposition~\ref{prop:s8-explicit-survivors} identifies the survivors.
Proposition~\ref{prop:s5-adjacent} gives leading coefficient $1$;
apply~\eqref{eq:s5-trace-target} and Lemma~\ref{lem:s7-regular-weights}
for the trace and degrees, respectively.
\end{proof}

\begin{corollary}\label{cor:s8-global-bound}
The number of regular labels with nonzero $\mu$-coefficient satisfies
\begin{equation}\label{eq:s8-global-three-bound}
 \#\{c\text{ regular}:\mu(g,c)\ne0\}
 \le 2\mathbf1_{\{r=p-1\}}
      +\mathbf1_{\{r\ge2\}}
      +\mathbf1_{\{r\le p-2\}}\le3.
\end{equation}
The bound is uniform in $p$ and $n$.
\end{corollary}
\begin{proof}
The main cell contributes at most two relative-Satake elements,
and only for $r=p-1$, by
Proposition~\ref{prop:s5-main-coefficient}.  Apply
Theorem~\ref{thm:s8-unique-exceptional-chain} to both adjacent
cells.  The last inequality follows by the cases
$r=0,1$, $2\le r\le p-2$, and $r=p-1$.
\end{proof}

\section{Relative Satake theory and the support of the \texorpdfstring{$\mu$}{mu}-coefficients}
\label{sec:main-cell-windows}

The remaining candidates are the two relative-Satake elements of
$\lambda_0$ when $r=p-1$; we identify them by parabolic double cosets.

Throughout the calculation for the cell indexed by $\lambda_0$ assume
\begin{equation}\label{eq:s9-critical-remainder}
 n=mp+p-1=(m+1)p-1,\quad L=m+1,\quad
 \lambda=(p^m,p-1),\quad
 a_0=(p-1)\binom L2+\binom{L-1}{2}.
\end{equation}
In these parameters the vacuum permutation and the fibres of $H$ are
\begin{equation}\label{eq:s9-linear-g}
 \ell_t=\begin{cases}L,&0\le t\le p-2,\\L-1,&t=p-1,\end{cases}
 \qquad B_t=Lt,\qquad
 g(i)=Li+K\quad(0\le i<n),
\end{equation}
where $K=-a_0$.  The equality $g(i)=Li+K$ uses $Lp=n+1$.

\subsection{The two weights arising from \texorpdfstring{$\lambda_0$}{lambda-0}}
\label{subsec:s9-weights}

Put $b=n-2p+1=(m-1)p\ge0$, and define
\begin{equation}\label{eq:s9-main-weights}
 \begin{aligned}
 \nu^{\mathrm{main}}_+&=(2,1^{p-2},0^{b},(-1)^p),\\
 \nu^{\mathrm{main}}_-&=(1^p,0^{b},(-1)^{p-2},-2).
 \end{aligned}
\end{equation}
Both are dominant zero-sum integer coordinates for
$\mathfrak{sl}_n$; they are distinct, since their first coordinates
are $2$ and $1$, and are exchanged by $\nu_i\mapsto-\nu_{n-1-i}$.
The zero block may be empty ($m=1$), and the blocks of length $p-2$
are empty for $p=2$.
In Dynkin notation they can also be written as
\begin{equation}\label{eq:s9-main-dynkin}
 \nu^{\mathrm{main}}_+=\omega_1+\omega_{p-1}+\omega_{n-p},
 \qquad
 \nu^{\mathrm{main}}_-=\omega_p+\omega_{n-p+1}+\omega_{n-1},
\end{equation}
where, if two displayed indices coincide, their fundamental weights
are added with multiplicity; this convention includes $p=2$.

\begin{lemma}\label{lem:s9-regular}
The weights in~\eqref{eq:s9-main-weights} satisfy the residue
multiplicity criterion~\eqref{eq:residue-multiplicities}, and hence
produce two distinct regular inverse windows $c_+$ and $c_-$ through
\eqref{eq:label-construct}.  Both have conformal label degree
\begin{equation}\label{eq:s9-main-degree}
 q\,d(\nu^{\mathrm{main}}_\pm)=(mp+1)q=(n-p+2)q
\end{equation}
at shifted level $p/q$, by the block equivalence of
Section~\ref{subsec:denominator}.
\end{lemma}
\begin{proof}
For $\nu^{\mathrm{main}}_+$, the heights $h_i=i-\nu_i$ are
\begin{equation}\label{eq:s9-plus-heights}
 h_i=\begin{cases}
 -2,&i=0,\\ i-1,&1\le i\le p-2,\\
 i,&p-1\le i\le n-p-1,\\ i+1,&n-p\le i\le n-1.
 \end{cases}
\end{equation}
The first $p-1$ heights are $(-2,0,1,\ldots,p-3)$ and
have the same residue multiset modulo $p$ as
$(0,1,\ldots,p-2)$.  The last $p$ heights are a translate of a
complete set of residues.  All other heights are unchanged.  Their
residue multiplicities are therefore precisely $\ell_t$.

For $\nu^{\mathrm{main}}_-$, the heights are
\begin{equation}\label{eq:s9-minus-heights}
 h_i=\begin{cases}
 i-1,&0\le i\le p-1,\\ i,&p\le i\le n-p,\\
 i+1,&n-p+1\le i\le n-2,\\ n+1,&i=n-1.
 \end{cases}
\end{equation}
The first $p$ heights are a complete set of residues.  In the
last $p-1$ positions, the replacement removes one residue class
and restores the same class, because
$(n-p+1)\equiv(n+1)\pmod p$.  Thus the residue counts again
match.  Dominance is immediate from the heights in both cases, so
Theorem~\ref{thm:regular-parameterization} gives regularity and
uniqueness of the windows.

For either weight, direct evaluation gives
$\left(\nu,\nu\right)=2p+2$ and
$\left(2\rho,\nu\right)=2pn-2p^2+2p-2$.
Substitution in~\eqref{eq:norm-degree} yields
$(\nu,\nu+2\rho)/(2p)=n-p+2$, proving the degree formula.
\end{proof}

\begin{lemma}\label{lem:s9-window-increments}
For $\nu=\nu^{\mathrm{main}}_+$ and $\nu^{\mathrm{main}}_-$, let
$\delta_i^\pm=c_{\nu}(i)-g(i)$.  Then, with $L=m+1$,
\begin{equation}\label{eq:s9-window-increments}
\begin{aligned}
 \delta_0^+&=-(2L-1),&\qquad
 \delta_i^+&=-L \quad(1\le i\le p-2),\\
 \delta_i^+&=L\quad(n-p\le i\le n-2),&
 \delta_{n-1}^+&=L-1;\\[2pt]
 \delta_0^-&=-(L-1),&
 \delta_i^-&=-L\quad(1\le i\le p-1),\\
 \delta_i^-&=L\quad(n-p+1\le i\le n-2),&
 \delta_{n-1}^-&=2L-1.
\end{aligned}
\end{equation}
All undisplayed increments vanish.  Empty ranges are omitted.
\end{lemma}
\begin{proof}
For the positive weight, the new heights in increasing order are
obtained from $0,1,\ldots,n-1$ by replacing $p-2$ with $-2$ and
$n-p$ with $n$. These replacements move the smallest height of residue $p-2$ down
one period and the largest of residue $p-1$ up one period, preserving
all fibre ranks. The new heights $-2,n$ have ranks $0,L-2$.
Thus~\eqref{eq:label-construct} gives the new window by
replacing $g(p-2)$ by $g(p-2)-n$ and $g(n-p)$ by $g(n-p)+n$,
and reordering. Subtracting $g(i)=Li+K$ gives $\delta_i^+$.
For the negative weight, the heights are the reflections of the
positive heights under $h\mapsto n-1-h$. The fibre lengths satisfy
$\ell_t=\ell_{(n-1-t)\bmod p}$, and $2K+L(n-1)=n-1$.
Consequently the reflected window is
$c_-(i)=n-1-c_+(n-1-i)$ (equivalently, use the reconstruction
formula with the reversed positions within the fibres). Since the vacuum has the
same symmetry, $\delta_i^-=-\delta_{n-1-i}^+$.
\end{proof}

\subsection{Parabolic double cosets in block coordinates}
\label{subsec:s9-signatures}

Recall the affine diagram automorphism $\rho_K$ from
Proposition~\ref{prop:s5-main-coefficient}:
\begin{equation}\label{eq:s9-rotation}
 (\rho_Kw)(i)=w(i+K)-K.
\end{equation}
By~\eqref{eq:s9-linear-g}, it sends the parabolic subgroup determined by $I=L(g)$ to the standard finite parabolic
\begin{equation}\label{eq:s9-standard-parabolic}
 \bar I=S\setminus\{s_0,s_L,s_{2L},\ldots,s_{(p-1)L}\},
 \qquad W_{\bar I}\simeq S_L^{p-1}\times S_{L-1}.
\end{equation}
In the standard numeric window the corresponding consecutive blocks
are
\begin{equation}\label{eq:s9-numeric-blocks}
 D_t=[Lt,Lt+\ell_t-1],\qquad0\le t<p.
\end{equation}

For an affine permutation $v$ and each $t$, define $\Sigma_t(v)$ to be the multiset of pairs
$(s,a)$ obtained by writing, for each $i\in D_t$,
\begin{equation}\label{eq:s9-block-transport}
 v(i)=an+Ls+j,\qquad0\le j<\ell_s,
\end{equation}
where $s\in\{0,\ldots,p-1\}$ is unique.

\begin{lemma}\label{lem:s9-signature}
For $v,v'\in\widetilde S_n$,
\begin{equation}\label{eq:s9-signature-equivalence}
 W_{\bar I}vW_{\bar I}=W_{\bar I}v'W_{\bar I}
 \quad\Longleftrightarrow\quad
 \Sigma_t(v)=\Sigma_t(v')\ \text{for all }0\le t<p.
\end{equation}
Moreover, the unique longest element of either double coset is
characterized by $\bar I\subseteq L(w)\cap R(w)$.
\end{lemma}
\begin{proof}
Right parabolic multiplication permutes positions within each $D_t$;
left multiplication permutes ranks within each $an+D_s$, periodically.
Thus both preserve $\Sigma_t$. Conversely, matching multisets allow a
right permutation aligning all pairs $(s,a)$ in each source block.
For each target block $s$, the ranks $0,\ldots,\ell_s-1$ each occur
exactly once in the fundamental window of either affine permutation.
Matching the aligned positions therefore defines a single bijection of
these ranks, valid in every translate of $D_s$. The product of these
bijections is a periodic left parabolic permutation aligning the values.
The longest-element criterion is the standard finite parabolic
double-coset theorem for Coxeter groups.
\end{proof}

The following formula computes these multisets for a regular label
explicitly without computing an affine matrix-ball
construction.

\begin{lemma}\label{lem:s9-height-signature}
For any regular highest weight $\nu$ and
$w_\nu=c_\nu g^{-1}u$, one has
\begin{equation}\label{eq:s9-weight-signature}
 \Sigma_t(\rho_K(w_\nu))=
 \left\{\left(
 (t-\nu_{t+kp})\bmod p,
 \left\lfloor\frac{t-\nu_{t+kp}}p\right\rfloor
 \right):0\le k<\ell_t\right\}.
\end{equation}
Here $x\bmod p$ is the representative in $\{0,\ldots,p-1\}$,
and the displayed braces denote a multiset.
\end{lemma}
\begin{proof}
For $i=na+B_t+b+K$, put $k=\ell_t-1-b$. By
Lemma~\ref{lem:s8-fibre-to-label}, $g^{-1}u(i)=t+kp+n(a-k)$.
Write $t+kp-\nu_{t+kp}=pA+t'$. Formula~\eqref{eq:label-construct}
gives $c_\nu(t+kp)=nA+B_{t'}+j+K$ for the corresponding fibre rank $j$.
Hence $\rho_K(w_\nu)(na+B_t+b)=n(a+A-k)+B_{t'}+j$; its pair is
$(t',A-k)$, with $A-k=\lfloor(t-\nu_{t+kp})/p\rfloor$.
\end{proof}

\subsection{Identification of the relative-Satake elements}
\label{subsec:s9-satake}

We now apply the conventions of \cite[Definitions~1.4 and~6.1,
Proposition~2.6 and equation~(2.4)]{CLGLP}.  In the \emph{row-reading} standard
tableau of shape $\lambda=(p^m,p-1)$, let $e_j$ be the
standard type-$A$ weight coordinate at position $j$ (the present
paragraph uses one-based positions, as in the cited source).
Define the two representatives
\begin{equation}\label{eq:s9-two-gammas}
 \gamma_+=e_1-e_n,\qquad
 \gamma_-=e_{mp+1}-e_{mp}.
\end{equation}
Under $P/Q_\lambda$ these are the highest weights of the two
relative characters $S_+$ and $S_-$ in
\eqref{eq:s5-Splusminus}, respectively.  In fact the long-row
coordinates have total weights $\pm1$, and the last short row
has total weight $\mp1$. As verified in the proof of
Theorem~\ref{thm:s5-first-trace}, both representatives belong to
$P^{(\lambda)}_+\cap Q$.

Let $u_\lambda\in S_n$ be the permutation obtained by reading
successive columns of the row-reading tableau, top to bottom.
Let $J_\lambda$ be its row parabolic and define
\begin{equation}\label{eq:s9-pseudotranslation}
 J_\lambda(\gamma)=
 \{j\in J_\lambda:\langle\gamma,\alpha_j\rangle=1\},
 \quad y_\gamma=w_{J_\lambda\setminus J_\lambda(\gamma)}w_{J_\lambda},
 \quad\tau_\gamma=t_\gamma y_\gamma,
 \quad z_\gamma=u_\lambda^{-1}\tau_\gamma u_\lambda.
\end{equation}
The published relative Satake element is, by definition,
\begin{equation}\label{eq:s9-mgamma}
 \mathsf m_{\gamma}=
 \max\bigl(W_{\bar I}z_\gamma W_{\bar I}\bigr).
\end{equation}

\begin{lemma}
\label{lem:s9-z-words}
Use zero-based numeric blocks $D_t$ as in
\eqref{eq:s9-numeric-blocks}.  The restriction of $z_+$ to the
\emph{input} blocks, written in input order, is
\begin{equation}\label{eq:s9-zplus-words}
 \begin{array}{c|l}
 D_0&(L,1,2,\ldots,L-2,-L)\\
 D_t,\ 1\le t\le p-2&((t+1)L,tL+1,\ldots,tL+L-2,tL-1)\\
 D_{p-1}&(n,(p-1)L+1,\ldots,(p-1)L+L-2).
 \end{array}
\end{equation}
For $z_-$ the corresponding words are
\begin{equation}\label{eq:s9-zminus-words}
 \begin{array}{c|l}
 D_t,\ 0\le t\le p-3&
 (tL,\ldots,tL+L-3,tL-\delta_{t0}-2(1-\delta_{t0}),
       (t+2)L-1)\\
 D_{p-2}&((p-2)L,\ldots,(p-2)L+L-3,
       (p-2)L-\delta_{p2}-2(1-\delta_{p2}),n+L-1)\\
 D_{p-1}&((p-1)L,\ldots,(p-1)L+L-3,(p-1)L-2),
 \end{array}
\end{equation}
where $\delta_{ab}$ is the Kronecker delta.  Empty ranges are
omitted, including the $p=2$ cases.  Consequently, with the
weights~\eqref{eq:s9-main-weights},
\begin{equation}\label{eq:s9-z-signature}
 \quad\Sigma_t(z_{\gamma_\pm})
       =\Sigma_t(\rho_K(w_{\nu^{\mathrm{main}}_\pm}))
       \quad(0\le t<p).
\end{equation}
\end{lemma}
\begin{proof}
See Appendix~\ref{app:satake}.
\end{proof}

\begin{theorem}
\label{thm:s9-main-identification}
Let $r=p-1$.  For $\gamma_+$ and $\gamma_-$ in
\eqref{eq:s9-two-gammas}, let $\mathsf m_{\gamma_\pm}$ be the
maximal-double-coset elements of
\cite[Definition~6.1]{CLGLP}.  Then
\begin{equation}\label{eq:s9-main-identities}
 c_{\nu^{\mathrm{main}}_+}g^{-1}u
    =\rho_K^{-1}(\mathsf m_{\gamma_+}),\qquad
 c_{\nu^{\mathrm{main}}_-}g^{-1}u
    =\rho_K^{-1}(\mathsf m_{\gamma_-}).
\end{equation}
Thus both elements in the cell indexed by $\lambda_0$ with nonzero
coefficient at the required order of the trace have regular inverse preimages, each unique.
Moreover their affine endpoint lengths satisfy
\begin{equation}\label{eq:s9-main-length}
 \ell(\mathsf m_{\gamma_\pm})=a_0+2mp-1.
\end{equation}
\end{theorem}
\begin{proof}
Set $w_\pm=c_{\nu^{\mathrm{main}}_\pm}g^{-1}u$. Regularity
(Lemma~\ref{lem:s9-regular}) and Theorem~\ref{thm:uniform-stars}
give $I\subseteq L(w_\pm)\cap R(w_\pm)$, hence
$\bar I\subseteq L(\rho_K(w_\pm))\cap R(\rho_K(w_\pm))$.
Lemmas~\ref{lem:s9-height-signature} and~\ref{lem:s9-z-words} identify
the signatures with those of $z_{\gamma_\pm}$; Lemma~\ref{lem:s9-signature}
then identifies $\rho_K(w_\pm)$ as the unique longest element of
$W_{\bar I}z_{\gamma_\pm}W_{\bar I}$, namely $\mathsf m_{\gamma_\pm}$
by~\eqref{eq:s9-mgamma}. The length is computed in Appendix~\ref{app:length}.
\end{proof}

\subsection{Classification of labels with nonzero \texorpdfstring{$\mu$}{mu}-coefficient}
\label{subsec:s9-global}

\begin{theorem}
\label{thm:s9-global-KL}
For $n\ge4$, $2\le p<n$, write $n=mp+r$ with $0\le r<p$.
With the conventions and results of Sections~\ref{sec:stars}--\ref{sec:plancherel},
the complete set of nonvacuum
regular inverse labels having nonzero Kazhdan--Lusztig $\mu$-coefficient is
\begin{equation}\label{eq:s9-global-set}
 \begin{aligned}
 \mathcal C_{n,p}={}&
  \{c_{(p-r+1)\theta}:r\ge2\}\\
 &\cup\{c_{(1^{r+1},0^{n-2r-2},(-1)^{r+1})}:
                                      r\le p-2\}\\
 &\cup\{c_{\nu^{\mathrm{main}}_+},
          c_{\nu^{\mathrm{main}}_-}:r=p-1\}.
 \end{aligned}
\end{equation}
\begin{equation}\label{eq:s9-label-weight}
 \mathcal C_{n,p}=\{c_\nu:\nu\in\mathcal S_{n,p}\},
\end{equation}
where $\mathcal S_{n,p}$ denotes the finite highest weights in
Theorem~\ref{thm:main}.

For every member of this set, $\mu(g,c)=1$;
all other nonvacuum regular inverse labels have $\mu$-coefficient zero.
Its cardinality is at most three, independently of $n$ and $p$.
The corresponding conformal degrees at shifted level
$p/q$, in the order of the three families in \eqref{eq:s9-global-set}, are
\begin{equation}\label{eq:s9-global-degrees}
 (m+1)(p-r+1)q,\qquad m(r+1)q,\qquad (mp+1)q.
\end{equation}
\end{theorem}
\begin{proof}
By Proposition~\ref{prop:s5-three-cell}, only three cells contribute.
Theorem~\ref{thm:s8-unique-exceptional-chain} classifies the adjacent
preimages. Proposition~\ref{prop:s5-main-coefficient} excludes the main
cell unless $r=p-1$, when Theorem~\ref{thm:s9-main-identification}
identifies both preimages. Theorem~\ref{thm:s5-first-trace} gives
coefficient one for each; the degrees follow from
Theorem~\ref{thm:s8-unique-exceptional-chain} and Lemma~\ref{lem:s9-regular}.
\end{proof}

\begin{example}
\label{ex:s9-n5p3}
Let $(n,p)=(5,3)$, so $m=1$, $r=2$, $K=-2$, and
$g=[-2,0,2,4,6]$.  The two weights from the cell indexed by $\lambda_0$ are
\[
 \nu^{\mathrm{main}}_+=(2,1,-1,-1,-1),\qquad
 \nu^{\mathrm{main}}_-=(1,1,1,-1,-2),
\]
with regular windows
\[
 c_+=[-5,-2,4,6,7],\qquad c_-=[-3,-2,0,6,9].
\]
Both have degree $4q$ and, by Theorem~\ref{thm:s9-global-KL},
$\mu$-coefficient one. The adjacent cell $\lambda_+$ supplies a
third weight $2\theta$, with the same coefficient and degree.
Thus the bound of three regular labels is attained already in
the case $n=5$, $p=3$.
\end{example}

\section{Proof of the main theorem}\label{sec:generation}

\subsection{A Bruhat antichain}\label{subsec:s10-antichain}

The Bruhat order on the parabolic labels is the ordinary affine
Bruhat order on the representatives $x=c_\nu^{-1}$, which are
longest in their right $W_I$-cosets.
Since inversion preserves this order, we may compare the inverse
windows $c_\nu$ directly. The height function $H$ of Section~3
provides a simple way to detect incomparability.

For $c\in W$ and $a\in\mathbb Z$, define
$M_c(a)=\max_{j\leq a} H(c(j)).$
The maximum exists by periodicity, since $H(c(j+n))=H(c(j))+p$
and $p>0$.

\begin{lemma}\label{lem:s10-prefix-monotonicity}
If $c\leq_{\rm Br} c'$ then $M_c(a)\leq M_{c'}(a)$ for every $a$.
For a regular inverse label of finite weight $\nu$ one has
\begin{equation}\label{eq:prefix-max}
 M_{c_\nu}(a)=\max\{a-\nu_a,\ n-1-\nu_{n-1}-p\},
 \qquad 0\leq a<n.
\end{equation}
\end{lemma}
\begin{proof}
It suffices to prove monotonicity for a Bruhat cover. A right
reflection exchanges pairs of positions $i+jn<l+jn$ ($j\in\mathbb Z$),
where $i$ and $l$ have distinct residues modulo $n$. In a
Bruhat-increasing step, $c(i)<c(l)$. At a fixed prefix, pairs with
both positions included preserve the multiset of values; a pair
with only its earlier position included replaces a value by a
larger one. The pairs are disjoint, and $H$ is nondecreasing by
Lemma~\ref{lem:height-fibres}. Thus the maximum cannot decrease.
This proves the claim for arbitrary Bruhat covers and hence for
the whole order.

For a regular inverse label the heights on the window are
$H(c_\nu(i))=i-\nu_i$, strictly increasing in $i$. The largest
height in the current prefix is $a-\nu_a$, while the largest
height in all preceding periods is $n-1-\nu_{n-1}-p$.
Taking the larger of these proves \eqref{eq:prefix-max}.
\end{proof}

\begin{proposition}\label{lem:s10-antichain}
The regular inverse labels $\mathcal C_{n,p}$ of
Theorem~\ref{thm:s9-global-KL} are pairwise incomparable in
ordinary affine Bruhat order. The corresponding parabolic labels
at every denominator have the same property.
\end{proposition}
\begin{proof}
Write $n=mp+r$, $0\leq r<p$. Use $c_{\rm lo}$ and $c_{\rm hi}$
for the adjacent-cell labels of weights
\[
 (1^{r+1},0^{n-2r-2},(-1)^{r+1}),\qquad (p-r+1)\theta,
\]
respectively, whenever the relevant row of the main theorem occurs.
Use $c_+$ and $c_-$ for the labels arising from $\lambda_0$ of Section~7.

If $2\leq r\leq p-2$, the only supported labels are
$c_{\rm lo}$ and $c_{\rm hi}$. Equation~\eqref{eq:prefix-max}
gives the two distinct prefix tests
\[
\begin{array}{@{}lcc@{}}
\toprule
 &M_c(n-2)&M_c(n-1)\\
\midrule
 c_{\rm lo}&n-1&n\\
 c_{\rm hi}&n-2&(m+1)p\\
\bottomrule
\end{array}
\]
Since $(m+1)p>n$, the two inequalities have opposite directions.
Lemma~\ref{lem:s10-prefix-monotonicity} therefore excludes either
Bruhat comparison.

Suppose now that $r=p-1$. The only candidates are $c_+,c_-$ and,
if $p\geq3$, $c_{\rm hi}$. For $p\geq3$, the values of the same
two prefix tests for $c_+$ are $(n-1,n)$, by the coordinate
formula \eqref{eq:s9-main-weights}. Thus $c_+$ and $c_{\rm hi}$
are incomparable by the preceding argument.

To compare the other pairs, use the affine Dynkin involution
\begin{equation}\label{eq:diagram-involution-window}
 \iota(c)(j)=n-1-c(n-1-j).
\end{equation}
It is conjugation by the reflection $j\mapsto n-1-j$ on $\mathbb Z$,
fixes $s_0$, and exchanges $s_i$ with $s_{n-i}$ for $1\leq i<n$.
In particular, it preserves length and Bruhat order. For $r=p-1$,
the formula $g(i)=(m+1)i+K$ and its reflection symmetry give
$\iota(g)=g$. The defining equation for $H$ then implies
$H(n-1-z)=n-1-H(z)$ for every $z\in\mathbb Z$. Hence on regular
labels the involution corresponds to $\nu_i\mapsto-\nu_{n-1-i}$,
so that
\[
 \iota(c_+)=c_-,\qquad \iota(c_{\rm hi})=c_{\rm hi}
 \quad\text{if }c_{\rm hi}\text{ occurs}.
\]
This proves the incomparability of $c_-$ and $c_{\rm hi}$.
Moreover, $c_+$ and $c_-$ are distinct and have equal length,
which excludes a strict Bruhat comparison. The same length argument
covers $p=2$, $r=1$. In all other remainder cases the support has
at most one element. Finally, inversion and the based Coxeter
identification of Theorem~\ref{thm:cat-denominator} preserve
incomparability, proving the assertion at arbitrary denominator.
\end{proof}

\subsection{Lifting highest-weight classes to singular vectors}\label{subsec:s10-lifting}

The lifting of highest-weight classes to singular vectors is a consequence of the highest-weight category
structure. At integral shifted level $p$, we use the
positive-shifted-level parabolic category structure of
\cite[Remark~3.1]{Gruber}, which refers to \cite[Section~4]{RCW},
together with the standard-filtration axiom for upper finite highest
weight categories \cite{BS}.
Gruber's remark asserts projective covers with generalized Verma
filtrations in the full positive-level block. Here ``full'' means
untruncated in the finite-weight-space category of Section~2,
not the larger category $\mathcal B_k^{\mathrm{lf}}$ used for the
comparison of levels. We use this result only at integral shifted level and deduce the
rational-level statement from Theorem~\ref{thm:cat-denominator}.
The weight order is reverse Bruhat: $z\succeq_{\rm HW}x$ if and only
if $z\leq_{\rm Br}x$. In the full parabolic block $\PP_k$, the
projective cover $P_x^J$ of the simple $L_x$ has a standard quotient
\begin{equation}\label{eq:lift-projective}
 0\longrightarrow K_x\longrightarrow P_x^J
 \longrightarrow\Delta_x^J\longrightarrow0,
\end{equation}
where $K_x$ has a finite filtration by standards $\Delta_z^J$ with
$z<_{\rm Br}x$. Projectivity in the full block, rather than in a finite Serre
quotient, is essential for the Ext vanishing below.

\begin{theorem}
\label{lem:s10-singular-lifting}
Suppose $k+h^\vee>0$ and the parabolic vacuum block has the
projective covers and standard filtrations just described. If the support
$\mathcal S$ of $Q_k$ is a finite Bruhat antichain, then, for every
supported label $x=(\nu,d)$, passage to coinvariants induces an
isomorphism
\begin{equation}\label{eq:lift-isomorphism}
 \Hom_{\gh}(\Delta_k^J(\nu,d),N_k)
 \xrightarrow{\ \sim\ }
 \Hom_{\g}(E_\nu,Q_k[d]).
\end{equation}
Lifting bases on the right for all supported labels gives a family of
affine singular highest-weight generators of $N_k$. Every generating
family of such vectors contains at least $\dim\Hom_{\g}(E_\nu,Q_k[d])$
vectors of weight $\nu$ and degree $d$, and the lifted bases attain
these bounds.
\end{theorem}
\begin{proof}
Induct on the finite set of degrees occurring in $Q_k$. Suppose
that singular lifts have been chosen for all supported labels of
degree strictly smaller than $d$, and let $M\subseteq N_k$ be their
current-generated submodule. If $r_y$ is the multiplicity of a
supported label $y$ of smaller degree, then $M$ is a quotient of
\[
 \bigoplus_{y\in\mathcal S_{<d}}(\Delta_y^J)^{\oplus r_y}.
\]
By PBW, $M$ is the $U(\un)$-span of the lifted finite modules. The
chosen lifts span the coinvariants in degrees below $d$. Since
negative current modes strictly raise degree, graded induction gives
\begin{equation}\label{eq:lift-low-degrees}
 M[a]=N_k[a]\quad(a<d),\qquad M[d]=(\un N_k)[d].
\end{equation}
For the second equality, each element of $(\un N_k)[d]$ is a sum of
negative-current actions on lower degrees, already in $M$. Conversely,
all generators of $M$ have degree less than $d$, so its degree-$d$
part is contained in $(\un N_k)[d]$.

Set $\overline N=N_k/M$. By \eqref{eq:lift-low-degrees} it has no
component of degree less than $d$, and
$\overline N[d]\cong Q_k[d]$. In particular $\up$ annihilates
$\overline N[d]$. The defining property of a parabolic Verma module
therefore gives, for each $x=(\nu,d)\in\mathcal S$,
\begin{equation}\label{eq:lift-top-hom}
 \Hom_{\gh}(\Delta_x^J,\overline N)
 \cong\Hom_{\g}(E_\nu,Q_k[d]).
\end{equation}

We claim that both $\Hom_{\PP_k}(\Delta_x^J,M)$ and
$\Ext^1_{\PP_k}(\Delta_x^J,M)$ vanish. Every simple subquotient
$L_z$ of $M$ is a simple subquotient of a standard $\Delta_y^J$
with $y\in\mathcal S_{<d}$, and consequently $y\leq_{\rm Br}z$.
The antichain property excludes $z\leq_{\rm Br}x$, since that
would imply $y\leq_{\rm Br}x$. Any nonzero image of a standard
$\Delta_z^J$ has its simple head $L_z$ as a quotient. It follows that
\begin{equation}\label{eq:lift-vanishing}
 \Hom_{\PP_k}(\Delta_z^J,M)=0\qquad(z\leq_{\rm Br}x).
\end{equation}
Apply this to the standard filtration of $K_x$ in
\eqref{eq:lift-projective}. If $F_j/F_{j-1}\cong\Delta_{z_j}^J$
is a section of the filtration, left exactness of $\Hom(-,M)$
and \eqref{eq:lift-vanishing} give an injection
$\Hom(F_j,M)\hookrightarrow\Hom(F_{j-1},M)$.
Starting with $F_0=0$ proves $\Hom(K_x,M)=0$.
Projectivity of $P_x^J$ in $\PP_k$ now gives
\[
 \Ext^1_{\PP_k}(\Delta_x^J,M)=0.
\]
Taking $z=x$ in \eqref{eq:lift-vanishing} gives the asserted Hom
vanishing as well.

The long exact sequence associated with
$0\to M\to N_k\to\overline N\to0$ consequently yields an isomorphism
\[
 \Hom_{\PP_k}(\Delta_x^J,N_k)
 \xrightarrow{\ \sim\ }\Hom_{\PP_k}(\Delta_x^J,\overline N).
\]
Together with \eqref{eq:lift-top-hom} this is precisely
\eqref{eq:lift-isomorphism}. Thus every map into the degree-$d$ coinvariant space lifts uniquely,
simultaneously for all labels of that degree.

At the end of the induction the lifted finite modules span $Q_k$.
Proposition~\ref{prop:cat-homology} implies that their $U(\un)$-span
is $N_k$. More generally, for any family of affine singular highest-weight
vectors in $N_k$, PBW identifies the current submodule they generate
with the $U(\un)$-span of their horizontal modules. This submodule is
an ideal since the currents generate $V^k(\g)$ and the Sugawara
conformal vector gives translation stability. The family thus generates
$N_k$ exactly when its horizontal modules span $Q_k$ after projection.
A nonzero singular highest-weight vector of weight $\nu$ and degree $d$
generates one copy of $E_\nu$ under the horizontal action, by
finite-dimensional semisimplicity. Its image contributes at most one
highest-weight line of this type to $Q_k[d]$. The stated lower bound
follows for each label, and the lifted bases attain it.
\end{proof}

\subsection{Completion of the proof}\label{subsec:s10-final}

\begin{proof}[Proof of Theorem~\ref{thm:main}]
For $2\leq p<n$, Theorem~\ref{thm:regular-parameterization} and the
support classification of Theorem~\ref{thm:s9-global-KL}, substituted
in \eqref{eq:cat-final-reduction}, give
\begin{equation}\label{eq:s10-quotient}
 Q_{k_q}\cong\bigoplus_{\nu\in\mathcal S_{n,p}} E_\nu[q d_1(\nu)],
 \qquad d_1(\nu)=\frac{(\nu,\nu+2\rho)}{2p}.
\end{equation}
The degrees \eqref{eq:s9-global-degrees} give the table. At $q=1$, Proposition~\ref{lem:s10-antichain} supplies the Bruhat antichain and the positive-level category result above supplies the projective covers and standard filtrations. Theorem~\ref{lem:s10-singular-lifting} therefore gives one-dimensional singular map spaces and a minimal generating family. Theorem~\ref{thm:cat-denominator} transports these spaces and their joint generation property to $k_q$, keeping the weights and multiplying degrees by $q$. By \eqref{eq:s10-quotient} and the PBW argument in the lifting theorem, at least one affine singular highest-weight generator is necessary for each supported pair; the transported family attains this bound.

For $p=1$, the noncritical simplicity criterion of \cite[Theorem~0.2.1]{GK} gives
$N_k=0$. For $p\geq n$, the denominator-one level $\ell=p-n$ is a
nonnegative integer. Its maximal ideal is generated by the usual
vacuum integrability vector of weight $(\ell+1)\theta$ and degree
$\ell+1$. Since the vector is in the lowest nonzero homogeneous
component of the ideal, and generates the ideal, its finite module
is the entire coinvariant quotient and occurs with multiplicity one.
The corresponding singular map space is one-dimensional. By
Theorem~\ref{thm:cat-denominator}, both the quotient multiplicity and
the singular map, together with its generation property, transport
to denominator $q$, with the degree multiplied by $q$.

\end{proof}

\section{The critical level and the all-level classification}\label{sec:critical}

At $k=-n$, the natural grading of $V^{-n}(\mathfrak{sl}_n)$ still
exists, but the Sugawara conformal vector does not. In particular,
closure under translation cannot simply be inferred from closure
under the affine current modes. We use $T$ for the translation
operator. Here $N_{-n}$ denotes the maximal proper \emph{graded} ideal, rather
than a maximal ideal at an arbitrary nonhomogeneous central character.

\begin{theorem}[Critical level]\label{thm:critical}
Let $n\geq2$ and put $V=V^{-n}(\mathfrak{sl}_n)$. Write
$Z=Z(V)$ for its vertex-algebra center and $\mathfrak m=Z_{>0}$
for the augmentation ideal of the center, with multiplication given
by the $(-1)$-product. There exist homogeneous central elements
$S_2,\ldots,S_n$, with $\deg S_i=i$, such that
\[
 Z=\mathbb C[T^jS_i\mid 2\leq i\leq n,\ j\geq0]
\]
is a polynomial algebra on the indicated independent variables.
Then the following statements hold.
\begin{enumerate}
\item $N_{-n}=\mathfrak m V=\langle S_2,\ldots,S_n\rangle_{\mathrm{VA}}$.
\item There is a natural graded $\g$-module isomorphism
\begin{equation}\label{eq:critical-coinv}
 Q_{-n}\cong \mathfrak m/\mathfrak m^2
       \cong\bigoplus_{i=2}^{n}\bigoplus_{j\geq0}E_0[i+j],
\end{equation}
under which the classes of $T^jS_i$ give a homogeneous basis.
In particular, with $u$ a formal variable,
\[
 \operatorname{Hilb}Q_{-n}(u)=\frac{u^2(1-u^{n-1})}{(1-u)^2}.
\]
The family $\{T^jS_i\mid 2\leq i\leq n,\ j\geq0\}$ is a minimal
family of homogeneous affine singular highest-weight generators of
$N_{-n}$ as an affine module. No finite such family exists.
\item Translation induces an operator on $Q_{-n}$, and
\begin{equation}\label{eq:critical-va-coinv}
 Q_{-n}/TQ_{-n}\cong
 \mathfrak m/(\mathfrak m^2+T\mathfrak m)
 \cong\bigoplus_{i=2}^n E_0[i].
\end{equation}
Consequently the minimum number of homogeneous affine singular
highest-weight generators of $N_{-n}$ as a vertex-algebra ideal
is $n-1$, attained by $S_2,\ldots,S_n$.
\end{enumerate}
\end{theorem}
\begin{proof}
The polynomial description is the Feigin--Frenkel theorem
\cite{FFcritical,FrenkelCritical}. Central vectors are annihilated by
$\g[t]$, and their $(-1)$-multiplication commutes with all current modes.
Thus every $T^jS_i$ is affine singular of weight zero.
By Frenkel--Gaitsgory, $V$ is flat over $Z$
\cite[Lemma~8.5 in the arXiv version]{FGcritical}, and
$V\otimes_Z Z/\mathfrak m$ is irreducible
\cite[\S8.8 in the arXiv version]{FGcritical}; see also
\cite[\S2, discussion preceding and following (10)]{AraCritical}.
Since $\mathfrak m$ is a differential ideal, $\mathfrak m V$ is stable
under current modes and $T$, hence is a vertex-algebra ideal. The
irreducible specialization (nonzero in degree zero) gives
$N_{-n}=\mathfrak m V$.
Any ideal containing the $S_i$ contains all $T^jS_i$ and their
$(-1)$-products with states (by skew symmetry). These generate
$\mathfrak m V$, proving (1).

Flatness gives $N_{-n}\cong\mathfrak m\otimes_Z V$ via multiplication.
The central action commutes with $\un$, and tensor products commute
with cokernels, so
\[
 Q_{-n}\cong\mathfrak m\otimes_Z H_0(\un,V)
              \cong\mathfrak m/\mathfrak m^2.
\]
Here PBW gives $H_0(\un,V)=\mathbb C\mathbf1$ with augmentation
$Z$-action. The isomorphism is induced by inclusion of central states.
The polynomial generators give the basis and Hilbert series in (2);
the horizontal action is trivial. PBW induction gives generation over
$U(\un)$, and each affine singular highest-weight vector contributes
at most one line to $Q_{-n}$, proving minimality. Proposition~\ref{prop:cat-homology}'s
homology argument applies also at critical level.

Since $[T,x(-r)]=r x(-r-1)$ for $r\geq1$, translation descends to
$Q_{-n}$. The isomorphism above is $T$-equivariant because $T$ preserves
$\mathfrak m^2$; quotienting by $T$ leaves just the classes of the $S_i$.
For any homogeneous affine singular highest-weight ideal generators,
let $F$ be the sum of their horizontal modules. Then
\[
 M=\sum_{j\geq0}U(\un)T^jF
\]
is stable under $T$ and all current modes: positive modes annihilate
$F$, and commuting them past $T$ using $[x(r),T]=r x(r-1)$ and
applying PBW proves invariance; zero modes commute with $T$.
Since currents generate $V$, the iterate identity and skew symmetry
make $M$ a vertex-algebra ideal, hence $M=N_{-n}$.
Its image in $Q_{-n}/TQ_{-n}$ is spanned by the images of the horizontal
modules of the generators, each contributing at most one line since
it is irreducible and the target is horizontal-trivial. This gives the
lower bound $n-1$, attained in (1).
\end{proof}

\begin{remark}
The critical-level statement is a consequence of the classical
center and specialization theorems. It does not assert scalar
uniqueness of singular lifts: in degree $d$, the dimension of
$Q_{-n}[d]$ is $\min(n-1,d-1)$ for $d\geq2$, and zero for $d<2$.
Even a fixed class can have different central lifts, differing by
an element of $\mathfrak m^2$. This is distinct from the
noncritical lifting statement of Theorem~\ref{thm:main}.
\end{remark}

\begin{corollary}[Classification at all levels]\label{cor:all-levels}
For every $n\geq2$ and $k\in\mathbb C$, let $s_{n,k}$ denote the
minimum number of homogeneous affine singular highest-weight vectors
needed to generate the maximal proper graded ideal of
$V^k(\mathfrak{sl}_n)$ as a vertex-algebra ideal. Then
\[
\begin{array}{@{}lll@{}}
\toprule
\text{Level condition}&Q_k&s_{n,k}\\
\midrule
 k+n\notin\mathbb Q_{\geq0}&0&0\\
 k+n=0&\displaystyle\bigoplus_{i=2}^n\bigoplus_{j\geq0}E_0[i+j]&n-1\\
 k+n=1/q&0&0\\
 k+n=p/q,\ p\geq n&E_{(p-n+1)\theta}[(p-n+1)q]&1\\
 k+n=p/q,\ 2\leq p<n&\text{Table of Theorem~\ref{thm:main}}&s(n,p)\\
\bottomrule
\end{array}
\]
All positive rational shifts are written in lowest terms, and
$s(n,p)$ is the indicator formula following Theorem~\ref{thm:main}.
In the last row the same table applies to $n=3$, as explained in
Corollary~\ref{cor:all-noncritical}. The singular representatives
are those described in that corollary and Theorem~\ref{thm:critical},
respectively. Away from the critical level, $s_{n,k}\leq3$ is sharp;
at the critical level the number of affine-module generators is
countably infinite, although the number of ideal generators is $n-1$.
\end{corollary}
\begin{proof}
Combine Corollary~\ref{cor:all-noncritical} and Theorem~\ref{thm:critical}.
\end{proof}

\appendix
\section{Auxiliary combinatorial identities}\label{app:combinatorics}

This appendix supplies the row-insertion identities used for the
adjacent cells and the block-coordinate and inversion calculations
for the cell indexed by $\lambda_0$. We retain the conventions of
Sections~\ref{sec:windows}, 6 and~7, numbering tableau rows and window
positions from zero.

\subsection{Row insertion for the permutation \texorpdfstring{$D_{L,s}$}{D}}\label{app:sandwich}
\begin{proof}[Proof of Lemma~\ref{lem:s8-sandwich}]
The map is a product of disjoint transpositions and fixed points,
so it is an involution.  Its one-line word consists of
\[
 (b+L-1,L-1,L-2,\ldots,1),\quad
 \operatorname{rev}(M_1),\ldots,\operatorname{rev}(M_s),\quad
 (b+L-2,\ldots,b,0).
\]
For $L>1$, insert the first $L$ letters by ordinary row insertion.
The insertion tableau has singleton rows $[1],\ldots,[L-1]$,
followed by the singleton row $[b+L-1]$.
Writing $b_j=L+(j-1)(L-1)$ for the start of $M_j$, insertion
of the decreasing words of the intervening blocks gives, for
$0\le i\le L-2$, row
\[
 [\,i+1,b_1+i,\ldots,b_s+i\,],
\]
and leaves $[b+L-1]$ in row $L-1$.  This assertion follows
inductively: one decreasing block appends one entry to each of the
first $L-1$ rows, without bumping the last singleton.
The final word $(b+L-2,\ldots,b,0)$ first inserts entries in the
first $L-1$ rows, and its final $0$ bumps the residual entries
through the last two rows.  The resulting tableau has, in row $i$
for $0\le i\le L-2$, entries
\[
 [\,i,b_1+i,\ldots,b_s+i,b+i\,],
\]
followed by singleton rows $[L-1]$ and $[b+L-1]$.
These are precisely the rows of $T_{L,s}$.  For $L=1,s=0$
the same assertion is the direct computation
$\operatorname{RSK}([1,0])=([0],[1])$ in both tableaux.
Since $D_{L,s}$ is an involution, RSK symmetry gives $P=Q$.
\end{proof}

\subsection{Row insertion for the permutation \texorpdfstring{$E_{m,s}$}{E}}\label{app:staircase}
\begin{proof}[Proof of Lemma~\ref{lem:s8-staircase}]
Disjointness of the transposed endpoint pairs makes $E_{m,s}$ an
involution.  For $s=0$, the assertion is
Lemma~\ref{lem:s8-sandwich} with $(L,s)=(m,0)$.
Suppose $s\ge1$.  Write $a_i$ and $e_i$ for the first and last
entries of $C_i$, respectively, so $a_0=0$.
The word on $C_0$ is
$(e_1,m-1,\ldots,1)$.  On $C_i$ for $1\le i\le s$ it is
\[
 (e_{i+1},a_i+m-1,\ldots,a_i+1,a_{i-1}),
\]
and on the final block it is
$(e_{s+1}-1,\ldots,a_{s+1},a_s)$.
The following gives a row-insertion invariant, including the
boundary cases $m=1$ and $s=1$.
After the first block $C_0$, the rows of the insertion tableau are
$[j+1]$ for $0\le j\le m-2$, followed by $[e_1]$.
After the first $k$ long blocks, for $1\le k\le s$, they are
\begin{align*}
 &[\,j,a_1+j,\ldots,a_{k-1}+j,a_k+j+1\,]
                      &&(0\le j\le m-2),\\
 &[\,m-1,a_1+m-1,\ldots,a_{k-1}+m-1,e_{k+1}\,]
                      &&(j=m-1),\\
 &[\,e_1,e_2,\ldots,e_k\,] &&(j=m).
\end{align*}
For the transition $k\to k+1$, the first $m$ letters of $C_{k+1}$ decrease and, apart from $e_{k+2}$, lie strictly between $a_{k+1}$ and $e_{k+1}$. They append $a_{k+1}+j+1$ in rows $0\le j\le m-2$ (all old entries there are smaller), and $e_{k+2}>e_{k+1}$ in row $m-1$. Inserting $a_k$ then bumps the old rightmost entries $a_k+1,\ldots,a_k+m-1,e_{k+1}$ successively, appending $e_{k+1}$ in row $m$. For $m=1$ the bump is directly from row zero. The same argument from the initial short-block rows gives $k=1$, with row $m$ initially empty.
For the final short block, its first $m-1$ letters append
$a_{s+1}+j$ to rows $0\le j\le m-2$. The final letter $a_s$
bumps the old rightmost entries through row $m-1$ and releases
$e_{s+1}$ into row $m$, giving rows
\begin{align*}
 &[\,j,a_1+j,\ldots,a_s+j,a_{s+1}+j\,]
                         &&(0\le j\le m-2),\\
 &[\,m-1,a_1+m-1,\ldots,a_s+m-1\,],\\
 &[\,e_1,e_2,\ldots,e_s,e_{s+1}\,].
\end{align*}
These are exactly the row sets of $U_{m,s}$.
By involution symmetry, the recording tableau is the same.
\end{proof}

\subsection{Double-coset calculations for \texorpdfstring{$\lambda_0$}{lambda-0}}\label{app:satake}
Assume $r=p-1$ and retain $L=m+1$ and the numeric blocks $D_t$ of
Section~7. We compute the pseudotranslation words and the associated multisets,
including the cases $p=2$ and $L=2$.

\begin{proof}[Proof of Lemma~\ref{lem:s9-z-words}]
Reading the columns of the row-standard tableau gives
\[
 u_\lambda=[0,p,2p,\ldots,mp,1,p+1,\ldots],
\]
with the entries omitted only when the corresponding row has ended.
The vector $\gamma_+$ puts $+1$ at the first entry of the first
long row and $-1$ at the last entry of the short row.  The
vector $\gamma_-$ puts $-1$ at the last entry of the last long
row and $+1$ at the first entry of the short row.

In the finite factor $y_\gamma$ of \eqref{eq:s9-pseudotranslation},
full row reversal followed by reversal of the two subrows split at
the first (last) edge gives the forward (backward) cyclic shift.
Unmarked rows are fixed. Thus for $\gamma_+$ the first long row
has the forward cyclic shift and the final short row has
the backward cyclic shift, while for $\gamma_-$ the last
long row has the backward shift and the final short row
the forward shift.  The statement also includes a row of
length one, when both shifts are the identity.

For clarity, let $(j,t)$ denote the box in row $j$ and column $t$,
with $0\le j\le m$ and zero-based numbering. Its column-reading
index is $Lt+j$ (the last column has only $m=L-1$ boxes). Under
$u_\lambda$ this index is sent to the row-reading index of the
same box. If the row shift sends $(j,t)$ to $(j,t')$, then
\[
 z_\gamma(Lt+j)=Lt'+j+n\varepsilon_{j,t'},
\]
where $\varepsilon_{j,t'}$ is $1$ at the positive marked box,
$-1$ at the negative marked box and zero elsewhere.
For $\gamma_+$ the row shifts occur at $j=0,m$, and for
$\gamma_-$ at $j=m-1,m$. All remaining boxes are fixed.
The positive marked box is $(0,0)$ for $\gamma_+$ and $(m,0)$
for $\gamma_-$; the negative marked box is $(m,p-2)$ for
$\gamma_+$ and $(m-1,p-1)$ for $\gamma_-$. Reading this formula
column by column gives~\eqref{eq:s9-zplus-words} and
\eqref{eq:s9-zminus-words}, with the indicated affine periods.

It remains to compare the multisets, which record only the target
block and affine period of each entry. For $z_+$ and $z_-$ the
words give the following two tables (a superscript is a
multiplicity):
\[
\begin{array}{c|l}
 t&\Sigma_t(z_+)\\\hline
 0&(0,0)^{L-2},\ (1,0),\ (p-2,-1)\\
 1\le t\le p-2&(t,0)^{L-2},\ (t-1,0),\ (t+1,0)\\
 p-1&(p-1,0)^{L-2},\ (0,1)
\end{array}
\]
\[
\begin{array}{c|l}
 t&\Sigma_t(z_-)\\\hline
 0\le t\le p-2&(t,0)^{L-2},\ A_t,\ B_t'\\
 p-1&(p-1,0)^{L-2},\ (p-2,0),
\end{array}
\qquad
\begin{aligned}
 A_t&=\begin{cases}(p-1,-1),&t=0,\\(t-1,0),&t>0,\end{cases}\\
 B_t'&=\begin{cases}(t+1,0),&t<p-2,\\(0,1),&t=p-2.\end{cases}
\end{aligned}
\]
On the weight side, each long fibre contains exactly one index
among the first $p$ positions and one among the last $p$ positions;
these indices are distinct even when $L=2$. In the positive case
the first contribution is the residue and quotient of $t-2$ for
$t=0$ and of $t-1$ for $1\le t\le p-2$; the last contribution is
that of $t+1$. All other entries are $(t,0)$. The short fibre
contains only the last contribution, together with $L-2$ unchanged
entries. In the negative case the first contribution in each long
fibre is that of $t-1$. The final contribution is that of $t+1$
for $t<p-2$ and of $t+2=p$ for $t=p-2$. In the short fibre
only the first contribution changes, to $(p-2,0)$.
These are precisely the two tables by
\eqref{eq:s9-weight-signature}. This proves the claimed equality,
including the cases $p=2$ and $L=2$.
\end{proof}

\subsection{The length formula for the elements in \texorpdfstring{$\lambda_0$}{lambda-0}}\label{app:length}
\begin{proof}[Proof of \eqref{eq:s9-main-length}]
We prove the length assertion of Theorem~\ref{thm:s9-main-identification} by counting inversions in height coordinates. Retain the notation of Section~7, and put $w_\pm=c_{\nu^{\mathrm{main}}_\pm}g^{-1}u$. Write $h_i=pa_i+t_i$
as in Theorem~\ref{thm:regular-parameterization}. Since $c$ is
increasing, the affine inversion formula reads
\[
 \ell(c)=\sum_{0\le i<j<n}\left\lfloor\frac{c(j)-c(i)}n\right\rfloor
 =\sum_{0\le i<j<n}\left\lfloor\frac{h_j-h_i}p\right\rfloor.
\]
Indeed, $B_{t_j}+j_j-(B_{t_i}+j_i)$ is strictly between
$-n$ and $n$, and is negative precisely when $t_j<t_i$:
when $t_j=t_i$ the ranks increase. Both floors therefore equal
$a_j-a_i-\mathbf1_{\{t_j<t_i\}}$.
For $g$, the heights are $0,1,\ldots,n-1$. For $c_+$, set
$a=p-2$ and $b=n-p$; the new height set replaces $a$ by $a-p$
and $b$ by $b+p$. Here $0\le a<b<n$. In the sum of the floors of
pairwise distances divided by $p$, the replacement of $a$ adds one
for every unchanged height greater than $a$ and zero for every
unchanged height smaller than $a$. There are $n-a-2$ heights
of the first kind. Similarly the replacement of $b$ adds one for
each of the $b-1$ unchanged heights smaller than $b$, and zero
for the heights greater than $b$. These assertions use $a<p$ and
$n-1-b<p$ at the two ends of the interval. The pair $\{a,b\}$
itself contributes an additional two. Hence
\[
 \ell(c_+)-\ell(g)=(n-a-2)+(b-1)+2=2mp-1.
\]
Reflection of the height set preserves all pairwise distances,
so the same formula holds for $c_-$. By the common decreasing
star sequence in Theorem~\ref{thm:uniform-stars},
$\ell(w_\pm)-\ell(u)=\ell(c_\pm)-\ell(g)$.
Since $\ell(u)=a_0$, this proves \eqref{eq:s9-main-length}.
\end{proof}

\end{document}